\documentclass{amsart}
\usepackage{amssymb}
\usepackage{amsthm}
\usepackage{url}
\usepackage{mathtools}
\mathtoolsset{showonlyrefs=true}
\allowdisplaybreaks
\usepackage{Article}
\usepackage{Symbols}
\usepackage{hyperref}
\usepackage[
	backend=biber,
	style=alphabetic,
	maxalphanames=4,
	sorting=nty,
	arxiv=abs,
	doi=true,
	url=true,
	isbn=false,
	eprint=true
]{biblatex}
\usepackage{xurl}
\usepackage{needspace}

\makeatletter
\renewcommand{\subsection}{ \@startsection{subsection}{2}{\z@}  {.5\linespacing\@plus.7\linespacing}  {.5\linespacing}  {\normalfont\bfseries}}
\makeatother

\counterwithin{equation}{section}

\renewcommand{\thetheorem}{\thesection.\arabic{theorem}}

\makeatletter
\newcommand{\undeclare@theorem}[1]{%
	\expandafter\let\csname #1\endcsname\relax
	\expandafter\let\csname end#1\endcsname\relax
}
\@for\@tempa:={theorem,definition,lemma,proposition,corollary,conj,remark,note,eg,fact}\do{%
	\undeclare@theorem{\@tempa}%
	\undeclare@theorem{\@tempa*}%
}
\let\c@theorem\relax
\let\thetheorem\relax
\makeatother

\theoremstyle{plain}
\newtheorem{theorem}{Theorem}[section]
\newtheorem{lemma}[theorem]{Lemma}
\newtheorem{proposition}[theorem]{Proposition}
\newtheorem{corollary}[theorem]{Corollary}
\newtheorem{fact}[theorem]{Fact}

\newtheorem*{theorem*}{Theorem}
\newtheorem*{lemma*}{Lemma}
\newtheorem*{proposition*}{Proposition}
\newtheorem*{corollary*}{Corollary}
\newtheorem*{conj*}{Conjecture}

\theoremstyle{definition}

\newtheorem{remark}[theorem]{Remark}

\newtheorem*{definition*}{Definition}

\DeclareFieldFormat[article]{book}{\mkbibemph{#1}}
\DeclareFieldFormat*{volume}{\mkbibbold{#1}}
\renewbibmacro{in:}{}
\DeclareFieldFormat{pages}{#1}

\renewbibmacro*{journal+issuetitle}{%
	\usebibmacro{journal}%
	\setunit*{\addspace}%
	\iffieldundef{series}
		{}
		{\newunit\printfield{series}\setunit{\addspace}}%
	\usebibmacro{volume+number+eid}%
	\setunit{\addspace}%
	\usebibmacro{issue+date}%
	\setunit{\addcolon\space}%
	\usebibmacro{issue}%
	\newunit
}

\DeclareFieldFormat*{title}{\mkbibemph{#1}}
\DeclareFieldFormat*{journaltitle}{\textnormal{#1}}

\AtEveryBibitem{%
	\clearfield{note}%
	\iffieldundef{eprint}{}{%
		\clearfield{howpublished}\clearfield{url}%
		\ifentrytype{misc}{\clearfield{doi}}{}%
	}%
	\iffieldundef{doi}{}{\iffieldundef{addendum}{\clearfield{url}}{}}%
	\iffieldundef{url}{\clearfield{urlyear}\clearfield{urlmonth}\clearfield{urlday}}{}%
}

\newcommand{\FD}{F_D}
\newcommand{\bv}[1]{\beta^{[#1]}}
\newcommand{\As}{\mathcal A}

\title[Lauricella Transformations and Correspondences]{Transformations of Lauricella's \(F_D\) and Correspondences between Hyperelliptic Curves}
\author{{\sc Nakano} Ryunosuke}
\address{Graduate School of Science, Hokkaido University, Sapporo 060-0810, Japan}
\email{nakano.ryunosuke.i3@elms.hokudai.ac.jp}
\subjclass[2020]{Primary 33C65; Secondary 14H50, 44A15}
\keywords{Lauricella function, algebraic transformation, spectral factorization, polynomial pencil, hyperelliptic curve, algebraic correspondence}

\begin{document}
\hypersetup{hidelinks}
\begin{abstract}
We construct rational coordinates on the curves defined by norm equations for quintic and sextic polynomial families and parametrize the real paths on which all roots of the selected factors lie in the left half-plane.
We use these coordinates to obtain Lauricella integral representations with specified branches for every nonnegative value of the pencil parameter in both families.
At the exponent one half, we construct algebraic correspondences from smooth curves of genera seven and four to smooth curves of genus two.
We prove that the adjoint of each induced homomorphism of Jacobians is twice a homomorphism \(f_0\) from the Jacobian of the curve of genus two to the Jacobian of the curve of genus seven or four.
For the adjoint \(f_0^\dagger\) of \(f_0\), the composition \(f_0^\dagger f_0\) is multiplication by \(n\) on the Jacobian of the curve of genus two, where \(n=4\) for the quintic family and \(n=3\) for the sextic family.
We also prove that \(f_0\) is not divisible by any integer greater than one and embeds the Jacobian of the curve of genus two into the Jacobian of the other curve, with induced polarization of type \((4,4)\) and \((3,3)\), respectively.
\end{abstract}
\maketitle
\raggedbottom
\enlargethispage{5pt}

\section{Introduction}
\label{cd:introduction}
Lauricella's function \(\FD\) is defined by the series \eqref{conn:fd-series}.
We study its restriction
\[
 \FD^{(N)}\left(\beta+\tfrac12;\bv N;N\beta;x_1,\ldots,x_N\right),
 \qquad N\in\{5,6\},
\]
where \(\beta\) is a complex parameter and \(\bv N\) denotes \(N\) copies of \(\beta\).
The arguments \(x_1,\ldots,x_N\) are given in \eqref{eq:quintic-argument-data} and \eqref{eq:sextic-arguments}.
They are determined by a polynomial pencil and depend on the real parameter \(\sigma\geq1\) of the families in \eqref{eq:quintic-pencil-data} and \eqref{eq:sextic-data} and on a real value \(E\) of the pencil parameter.
The Euler integral for \(\FD\) is given in \cite[Eq.~(1)]{MatsumotoOhara2009}.

In this paper, we use a norm identity and a trace formula for odd power sums of roots to construct algebraic correspondences.
We summarize the geometric result for the two pencils of Theorems~\ref{thm:quintic-two-term} and \ref{thm:sextic-two-term}.
For the quintic pencil, we use \(Q_0\) from \eqref{eq:quintic-pencil-data} and \(M,\alpha\) from \eqref{eq:quintic-polynomial-data}.
For the sextic pencil, we put \(Q_0=H^2\), where \(H\), \(\alpha\), and \(M\) are defined in \eqref{eq:sextic-data}, \eqref{eq:sextic-endpoint}, and \eqref{eq:sextic-M}, respectively.
For \(E\in\C\), we put
\[
 \begin{aligned}
 C_E&:\quad y^2=Q_0(v)+Ev,\\
 T_E&:\quad \xi^2=M(r)-Er^8/\alpha^2
       &&\text{for the quintic pencil},\\
 T_E&:\quad \xi^2=M(x)-Ex^5/\alpha^2
       &&\text{for the sextic pencil}.
 \end{aligned}
\]
The same letters denote the smooth projective models when the defining polynomials are squarefree.
For each fixed \(\sigma\), the defining polynomials of \(C_E\) and \(T_E\) are squarefree for all but finitely many values of \(E\).
Then we have the following theorem.

\begin{theorem}\label{thm:polarized-main-result}
Suppose that \(\sigma\geq1\) and \(E\in\C\), with \(Q_0,M,\alpha\) as in \eqref{eq:quintic-pencil-data} and \eqref{eq:quintic-polynomial-data} for the quintic pencil, or with \(Q_0=H^2\) and \(H,\alpha,M\) as in \eqref{eq:sextic-data}, \eqref{eq:sextic-endpoint}, and \eqref{eq:sextic-M} for the sextic pencil.
Suppose also that the defining polynomials of \(C_E\) and \(T_E\) are squarefree.
There is an algebraic correspondence
\[
 C_E\xleftarrow{\ p\ }D_E\xrightarrow{\ q\ }T_E
\]
for which the genera of \(C_E\) and \(T_E\), the degrees of \(p\) and \(q\), and the integer \(m\) in the composition formula below are
\[
\begin{array}{c|ccccc}
 &g(C_E)&g(T_E)&\deg p&\deg q&m\\ \hline
 \text{quintic}&2&7&16&5&16\\
 \text{sextic}&2&4&10&6&12.
\end{array}
\]
Here \(D_E\) is the disjoint union of the compact normalizations of all components of the correspondence, and the degrees include all components.
The homomorphism
\[
 \Psi=p_*q^*:\operatorname{Jac}(T_E)\longrightarrow\operatorname{Jac}(C_E)
\]
is surjective.
For the adjoint \(\Psi^\dagger=q_*p^*\) with respect to the canonical principal polarizations, the composition is multiplication by \(m\) on \(\operatorname{Jac}(C_E)\):
\[
 \Psi\Psi^\dagger=[m].
\]
We put \(f=\Psi^\dagger\) and \(n=m/4\).
There is a unique homomorphism \(f_0:\operatorname{Jac}(C_E)\to\operatorname{Jac}(T_E)\) such that
\[
 f=2f_0,\qquad f_0^\dagger f_0=[n],\qquad
 f_0^*[\Theta_T]=n[\Theta_C].
\]
Here \([\Theta_C],[\Theta_T]\) are the canonical principal polarization classes.
The homomorphism \(f_0\) is not divisible by any integer \(d\geq2\) in the group of homomorphisms from \(\operatorname{Jac}(C_E)\) to \(\operatorname{Jac}(T_E)\).
The homomorphism \(f_0\) is an embedding, and the induced polarization on its image has type \((n,n)\), namely \((4,4)\) for the quintic pencil and \((3,3)\) for the sextic pencil.
The kernel of \(f\) is exactly \(\operatorname{Jac}(C_E)[2]\).
The adjoint \(f_0^\dagger\) is surjective with connected kernel.
By addition, we obtain an isogeny from the product of \(\operatorname{im}f_0\) and \(\ker f_0^\dagger\) to \(\operatorname{Jac}(T_E)\).
This isogeny has degree \(n^4\), namely \(256\) in the quintic case and \(81\) in the sextic case.
\end{theorem}

Theorem~\ref{thm:period-correspondence} gives the correspondence and the traces of a basis of regular differentials.
Theorem~\ref{thm:polarized-composition} computes the composition \(\Psi f\) and the pullback \(f^*[\Theta_T]\).
Proposition~\ref{prop:integral-normalization} proves the divisibility of \(f\) by two in the group of homomorphisms.
Theorem~\ref{thm:normalized-kernel-trivial} determines the kernel of \(f_0\), and Corollary~\ref{cor:determined-polarization} gives the induced polarizations and isogeny degrees.
By Theorem~\ref{thm:polarized-composition}, the correspondence also specifies a rational idempotent of the target Jacobian.
The assertions of Theorem~\ref{thm:polarized-main-result} concern the exponent \(\beta=1/2\) and the smooth curves \(C_E\) and \(T_E\).
We treat the general complex exponent by Mellin integrals and analytic continuation.

The quintic correspondence is obtained from the construction of Kanev and Lange \cite[\S\S2.13--2.14 and Remark~3.9, author manuscript arXiv:0707.0364v1]{KanevLange2008Polarization}.
Proposition~\ref{prop:quintic-lifting-tower} identifies \(T_E\) with the normalization of a component in the construction and gives the ramification of the double cover in the construction.
Pullback and pushforward maps are adjoint for the canonical principal polarizations; see \cite[\S~2, (2.1)--(2.3); (4.6)]{KumarMukamel2016Correspondences}.
The cotangent action of a correspondence is computed by pullback followed by a field trace \cite[(4.1)--(4.2)]{KumarMukamel2016Correspondences}.
In \cite[Theorem~3.8]{BorowkaSankaran2017Hyperelliptic}, theta-divisor embeddings are related to hyperelliptic curves of genus four whose Jacobians contain complementary surfaces with restricted polarization of type \((1,3)\).
In \cite[Theorem~1.1]{BruinKulkarni2025Decomposable}, polarized \((2,2)\) decompositions are related to double covers and Prym varieties.
In \cite[Remark~1.2]{BruinKulkarni2025Decomposable}, isogeny decompositions are described by rational idempotents.
Lange and Ortega show that a connected non-cyclic \'etale triple covering of a curve of genus two has a hyperelliptic covering curve of genus four and that the Prym variety of this covering, with its principal polarization, is the Jacobian of a curve of genus two; see \cite[Corollary~3.4 and Theorems~4.9 and~4.17, arXiv:0911.5224v2]{LangeOrtegaTriple}.
The Prym variety has a polarization of type \((3,3)\) induced by the canonical principal polarization of the Jacobian of the covering curve; see \cite[Proposition~3.3, the same author manuscript]{LangeOrtegaTriple}.
For the specified sextic family, we construct the curves and the correspondence explicitly and determine \(\ker f\) and \(\ker f_0\) whenever the defining polynomials of both curves are squarefree.
For the same sextic family, Theorem~\ref{thm:sextic-two-term} gives a transformation with specified branches.
We compute the pullback of the canonical principal polarization of \(\operatorname{Jac}(T_E)\) by \(f\), which has finite kernel.
We prove that \(\ker f\) is exactly the two-torsion subgroup of \(\operatorname{Jac}(C_E)\).
After we divide \(f\) by two in the group of homomorphisms of abelian varieties, monodromy excludes a nonzero kernel of \(f_0\) in every smooth fiber.
For the quintic pencil, continuation of the roots of \(Q_0(v)+Ev\) around loops induces an irreducible action on the two-torsion subgroup.
For the sextic pencil, the monodromy at infinity acts irreducibly on the three-torsion subgroup of \(\operatorname{Jac}(C_E)\).
Thus \(f_0\) identifies \(\operatorname{Jac}(C_E)\), where \(C_E\) has genus two, with a polarized abelian subvariety of \(\operatorname{Jac}(T_E)\); see Corollary~\ref{cor:determined-polarization}.

For \(P(z)=\prod_{j=1}^N(1+p_jz)\), we consider the norm equation
\[
 P(\sqrt{-1}\sqrt v)P(-\sqrt{-1}\sqrt v)=Q_0(v)+\mu v,
\]
where, in this paragraph, \(Q_0\) is any polynomial in \(\R[v]\) with \(\deg Q_0=N\), \(Q_0(0)=1\), and \(Q_0(v)>0\) for \(v\geq0\), and where \(\mu\geq0\).
We choose the numbers \(p_j\) with \(\Re p_j>0\) and put \(\As_-(\mu)=\sum_jp_j^{-1}\).
The norm equation defines an algebraic curve in the coefficients of \(P\), and the inequalities \(\Re p_j>0\) select a real path on that curve.
The resulting identity is \(P(z)P(-z)=Q_0(-z^2)-\mu z^2\), with \(P(0)=1\) and all roots of \(P\) in the left half-plane.
Selecting the factor with these roots is polynomial spectral factorization.
We use this factorization to construct rational coordinates on the selected components of the curve defined by the norm equation and to determine their whole real paths.
The norm identity alone gives the algebraic correspondence and expresses the traces through odd power sums of the roots of \(P\); see Proposition~\ref{prop:norm-trace-principle}.
For the specified families, the coefficient equations reduce to double covers with discriminants of degree six.
We choose the two families by their factorizable fibers in \eqref{eq:quintic-pencil-data}--\eqref{eq:quintic-two-fibers} and \eqref{eq:sextic-two-fibers}.
These fibers give squared factors in the discriminants obtained by eliminating coefficients, and removing these factors gives conics with rational coordinates.
We use these rational coordinates to express \(\As_-\) in each family as a rational function whose derivative consists of two monomials.
We then verify that these coordinates cover the real paths; the factorizations in \eqref{eq:quintic-two-fibers} and \eqref{eq:sextic-two-fibers} alone do not prove this assertion.
We use the integral \eqref{eq:reciprocal-kernel} for \(\As_-'\), whose integrand is positive, to identify the whole real paths and to prove that the pencil parameter has nonzero derivative at their finite endpoints.
Both real paths include the value \(\mu=0\) of the pencil parameter.
For \(\sigma>1\), the factorizable sextic fiber in \eqref{eq:sextic-two-fibers} is an explicit interior point of the sextic real path.
The continuation in Lemma~\ref{lem:euler-continuation} includes positive integer values of \(\beta\).

The number of Lauricella terms records the number of monomials in the polynomial factor of the transformed integrand.
The finite expansion with upper parameters \(-1\) also gives a single \(\FD^{(17)}\) or \(\FD^{(10)}\); see Fact~\ref{fact:negative-parameters} and \eqref{eq:quintic-single-target}--\eqref{eq:sextic-single-target}.
We use the two-term transformations to retain \(\beta\) as the repeated upper parameter of each Lauricella function.
Transformations by polynomial substitutions and by two orders of integration are treated in \cite[\S2]{ErnstKarlsson2024} and \cite[\S\S5.2.1--5.2.2]{WangYuZheng2026}, respectively.
For integer samples of powers of a reciprocal quadratic rational function, Raghava \cite[Eqs.~(1.4), (6.2)--(6.4)]{Raghava2026ReciprocalMellin} reduces the generating function to a Mellin integral with a quadratic denominator.
Here we use Mellin integrals and rational coordinates on the real paths of spectral factors to construct Lauricella transformations; see Proposition~\ref{thm:mellin} and Theorems~\ref{thm:quintic-two-term} and \ref{thm:sextic-two-term}.
The real paths also identify two real Abelian integrals, with specified endpoints, as integrals of the explicit traces on \(T_E\).

At \(\sigma=1\), Corollaries~\ref{cor:quintic-five-four} and \ref{cor:sextic-five-four} express the source functions by \({}_5F_4\).
At this value of \(\sigma\), the functions \(\As_-\) of both pencils belong to the algebraic hypergeometric family in \cite[Theorem~4.4(ii), arXiv:0906.3485v4]{Maier2014}.
To specify the parameters and branches, we take \(N=5\) or \(6\), \(0<\mu\ll1\), and put \(t_j=1-p_j^{-2}\) and \(\widehat t_j=\mu^{-1/N}t_j\), with the positive real \(N\)th root of \(\mu\).
Then
\[
t_j^N+\mu t_j-\mu=0,\qquad
\widehat t_j^{\,N}+\mu^{1/N}\widehat t_j-1=0.
\]
We put \(\varepsilon_N=\exp(2\pi\sqrt{-1}/N)\) and number the roots so that \(\widehat t_j\to\varepsilon_N^{-(j-1)}\) as \(\mu\to0^+\).
In Maier's notation, we take \(p=1\), \(q=N-1\), \(n=N\), \(g=-\mu^{1/N}\), \(\beta=1\), \(a=-1/2\), and \(\ell=\kappa=0\).
His variable then satisfies \(\zeta^{-1}=-(N-1)^{N-1}\mu/N^N\), and the powers of the roots in his sum satisfy
\[
\bigl[\varepsilon_N^{j-1}\widehat t_j\bigr]^{N/2}
=(1-t_j)^{1/2}=p_j^{-1}.
\]
All powers in this equality are the branches tending to \(1\) as \(\mu\to0^+\).
Since his function \(F_0\) equals \(1\), his theorem represents \(N^{-1}\As_-(\mu)\) near \(\mu=0\).
With the choice \(\Re p_j>0\), we continue \(\As_-\) along \(\mu>0\); at multiple roots, \(\As_-\) is interpreted by continuity as in Section~\ref{sec:mellin}.
For \(\sigma>1\), the quintic and sextic pencils have fibers with multiplicity partitions \(2+2+1\) and \(2+2+2\), respectively.
These partitions do not occur in the pencils \((1+v)^N+\mu v\).
The multiplicity partitions exclude the identification of the quintic and sextic pencils with the pencils \((1+v)^N+\mu v\) under a M\"obius change of \(v\) and a projective change of the pencil generators; see Proposition~\ref{prop:fd-fiber-obstruction}.

The construction is also related to the method of the paper \textit{Integer Parameter Shifts in One-Variable Restrictions of Lauricella's \(F_C\)} \cite{Nakano2026FCRestrictions}.
In both papers, we start from a product of factors at cyclically related arguments and obtain Lauricella representations from a rationality property.
Here we construct rational coordinates on a curve defined by the norm equation and use Mellin integrals to obtain the Lauricella representations.
In \cite{Nakano2026FCRestrictions}, the shifted coefficients are products of rational functions of the index and the terms of one coefficient sequence, and the coefficients are multiplied by Pochhammer factors involving the upper parameters.
The two methods use the rationality of different intermediate objects under different hypotheses.

\section{Series and Euler integrals}
\label{cd:preliminaries}
In this section, we collect the series and integral formulas used in the proofs.
For \(z\in\C\) and \(m\in\Z_{\geq0}\), we put \((z)_0=1\) and \((z)_m=z(z+1)\cdots(z+m-1)\).
For a positive integer \(k\), \(\boldsymbol m=(m_1,\ldots,m_k)\in\Z_{\geq0}^k\), and \(\boldsymbol x=(x_1,\ldots,x_k)\in\C^k\), we put
\[
|\boldsymbol m|=\sum_{i=1}^k m_i,\qquad
\boldsymbol m!=\prod_{i=1}^k m_i!,\qquad
\boldsymbol x^{\boldsymbol m}=\prod_{i=1}^k x_i^{m_i}.
\]
We use the definition
\begin{equation}
\label{conn:fd-series}
\FD^{(k)}(a;b_1,\ldots,b_k;c;\boldsymbol x)
=\sum_{\boldsymbol m\geq0}
 \frac{(a)_{|\boldsymbol m|}\prod_i(b_i)_{m_i}}
      {(c)_{|\boldsymbol m|}\boldsymbol m!}\boldsymbol x^{\boldsymbol m}.
\end{equation}
Here the lower parameter avoids \(\Z_{\leq0}\).
The series converges absolutely on \(\max_i|x_i|<1\).
We put
\begin{equation}
\label{conn:pfq-series}
{}_pF_q\left(\begin{matrix}u_1,\ldots,u_p\\v_1,\ldots,v_q\end{matrix};z\right)
=\sum_{m\geq0}\frac{\prod_{j=1}^p(u_j)_m}{\prod_{j=1}^q(v_j)_m}\frac{z^m}{m!}.
\end{equation}
For \(p=q+1\), we use the series \eqref{conn:pfq-series} for \(|z|<1\) and continue the germ of \({}_pF_q\) at \(z=0\) along the path specified at each use of \({}_pF_q\).

We put \(\mathrm B(u,v)=\varGamma(u)\varGamma(v)/\varGamma(u+v)\).

We specify the branches in the Euler integral before stating Fact~\ref{conn:fd-euler}.
We take \(x_j\in\C\setminus[1,\infty)\) and use the logarithms of \(1-x_jt\) that vanish at \(t=0\).
These logarithms exist on \(0\leq t\leq1\).
Then we have the following fact.
\begin{fact}
\label{conn:fd-euler}
For \(\Re c>\Re a>0\), we have
\begin{equation}
\label{eq:euler}
\begin{aligned}
&\FD^{(k)}(a;b_1,\ldots,b_k;c;x_1,\ldots,x_k)\\
&\quad=\frac{\varGamma(c)}{\varGamma(a)\varGamma(c-a)}
\int_0^1t^{a-1}(1-t)^{c-a-1}
\prod_{j=1}^k(1-x_jt)^{-b_j}dt;
\end{aligned}
\end{equation}
see \cite[Eq.~(1)]{MatsumotoOhara2009}.
\end{fact}

For \(P(z)=\prod_{j=1}^N(1+p_jz)\), we define the norm of \(P\) for the quadratic extension given by \(z^2=-v\) as
\[
 \mathcal N_2[P](v)=P(\sqrt{-1}\sqrt v)P(-\sqrt{-1}\sqrt v)
 =\prod_{j=1}^N(1+p_j^2v).
\]
We fix polynomials \(Q,R\) with \(Q(0)=1\), \(R(0)=0\), and \(\deg R<\deg Q=N\).
We also fix the constant coefficient of \(P\) and one value of its leading coefficient.
Then the equation
\begin{equation}\label{eq:norm-pencil}
 \mathcal N_2[P](v)=Q(v)+\lambda R(v)
\end{equation}
defines a curve in the coefficients of \(P\).
The parameter \(\lambda\) determines the polynomial \(Q+\lambda R\) of the pencil generated by \(Q\) and \(R\).
We write \(\bv m\) for a list of \(m\) copies of the complex parameter \(\beta\).
When a polynomial is written as \(\prod_j(1-x_jt)\), we count the numbers \(x_j\) with multiplicity and append zeros if the degree drops.

We record the finite expansion obtained by multiplying the Euler integrand by a polynomial.
\begin{fact}[{\cite[Theorems~6--7, Eqs.~(13), (15)]{ErnstKarlsson2024}}]
\label{fact:negative-parameters}
For positive integers \(n,m\) and complex parameters \(a,b_1,\ldots,b_n,c\) with \(c\notin\Z_{\leq0}\), we have the following identity of germs at the origin.
\begin{align}
\label{eq:negative-parameter-expansion}
&\FD^{(n+m)}\left(a;b_1,\ldots,b_n,\underbrace{-1,\ldots,-1}_{m};c;
z_1,\ldots,z_n,w_1,\ldots,w_m\right)\notag\\
&\quad=\sum_{S\subseteq\{1,\ldots,m\}}
(-1)^{|S|}\!\left(\prod_{j\in S}w_j\right)
\frac{(a)_{|S|}}{(c)_{|S|}}
\FD^{(n)}\left(a+|S|;b_1,\ldots,b_n;c+|S|;z_1,\ldots,z_n\right).
\end{align}
The identity continues to hold when both sides are continued along the same paths of their arguments and the Euler integrals use the same logarithms.
\end{fact}
\begin{proof}
For \(\Re c>\Re a>0\), expand \(\prod_{j=1}^m(1-w_jt)\) in the Euler integral \eqref{eq:euler}.
The beta factor of a term of degree \(|S|\) is multiplied by \((a)_{|S|}/(c)_{|S|}\).
Coefficient comparison and meromorphic continuation give the stated identity near the origin and its continuation along the same paths on both sides.
\end{proof}

\section{Mellin integrals and real paths}
\label{sec:mellin}
In this section, we express Mellin integrals in terms of sums of the numbers \(p_j\) and their reciprocals.
Throughout this section, we assume
\begin{equation}\label{eq:pencil-assumptions}
 \begin{gathered}
 Q,R\in\R[v],\quad Q(0)=1,\quad Q(v)>0\ (v\geq0),\quad
 R(v)>0\ (v>0),\\
 R(0)=0,\quad M=\deg R<N=\deg Q,\qquad m=\ord_{v=0}R\geq1.
 \end{gathered}
\end{equation}
For \(\lambda\geq0\), we set \(Q_\lambda=Q+\lambda R\) and denote the roots of \(Q_\lambda\) by \(\rho_1(\lambda),\ldots,\rho_N(\lambda)\).
We choose
\[
 p_j(\lambda)=(-\rho_j(\lambda))^{-1/2},\qquad \Re p_j(\lambda)>0,
 \qquad P_\lambda(z)=\prod_{j=1}^N(1+p_j(\lambda)z).
\]
We have \(P_\lambda(z)P_\lambda(-z)=Q_\lambda(-z^2)\) and \(P_\lambda(0)=1\).
Every root of \(P_\lambda\) lies in the left half-plane.
The factor determined by these conditions is the spectral factor of \(Q_\lambda(-z^2)\).
The coefficients of \(P_\lambda\), with \(\lambda\geq0\), trace a real path on the curve defined by \eqref{eq:norm-pencil}.
The polynomial \(P_\lambda\) has real coefficients and satisfies \eqref{eq:norm-pencil}.
Its leading coefficient is the positive square root of the leading coefficient of \(Q\).
The coefficients of \(P_\lambda\) are real analytic in \(\lambda\), including the values of \(\lambda\) at which roots of \(Q_\lambda\) coincide.
For a fixed \(\lambda_0\geq0\), we choose a positively oriented contour \(\gamma\) in \(\C\setminus[0,\infty)\) enclosing all roots of \(Q_{\lambda_0}\).
The contour \(\gamma\) also encloses all roots of every polynomial with coefficients near those of \(Q_{\lambda_0}\), and
\[
 \sum_{j=1}^N p_j(\lambda)^k
 =\frac1{2\pi\sqrt{-1}}\int_\gamma
       (-z)^{-k/2}\frac{\partial_z Q_\lambda(z)}{Q_\lambda(z)} dz,
 \qquad k=-1,1,\ldots,N.
\]
These contour integrals are holomorphic in the coefficients of \(Q_\lambda\).
Newton's identities give the asserted analyticity of the coefficients of \(P_\lambda\).

We put
\[
 \As_+(\lambda)=\sum_{j=1}^Np_j(\lambda),\qquad
 \As_-(\lambda)=\sum_{j=1}^Np_j(\lambda)^{-1}.
\]
We use these symmetric expressions in the Mellin integral identities of Proposition~\ref{thm:mellin}.
The following lemma gives the two kernels used below.
\begin{lemma}\label{lem:root-kernel}
Under \eqref{eq:pencil-assumptions}, we have
\begin{align}
 2\pi\As_+'(\lambda)
 &=\int_0^\infty v^{-3/2}\frac{R(v)}{Q_\lambda(v)} dv,
 \label{eq:positive-kernel}\\
 2\pi\As_-'(\lambda)
 &=\int_0^\infty v^{-1/2}\frac{R(v)}{Q_\lambda(v)} dv.
 \label{eq:reciprocal-kernel}
\end{align}
Both derivatives are positive for \(\lambda\geq0\).
\end{lemma}
\begin{proof}
We assume first that the roots of \(Q_\lambda\) are simple.
Differentiating \(Q_\lambda(\rho_j)=0\) gives
\[
 \rho_j'=-\frac{R(\rho_j)}{\partial_vQ_\lambda(\rho_j)},\qquad
 \As_+'=\frac12\sum_j
 \frac{(-\rho_j)^{-1/2}R(\rho_j)}{\rho_j\partial_vQ_\lambda(\rho_j)}.
\]
By the assumptions on the degrees and the constant terms, we have
\[
 \frac{R(v)}{vQ_\lambda(v)}
 =\sum_j\frac{R(\rho_j)}{\rho_j\partial_vQ_\lambda(\rho_j)}
              \frac1{v-\rho_j}.
\]
We use the beta integral \cite[(5.12.3)]{DLMF}, also given in \cite[Chapter~5]{NIST2010}, in the form
\[
 \int_0^\infty\frac{v^{-1/2}}{v-\rho} dv
       =\pi(-\rho)^{-1/2},\qquad \rho\in\C\setminus[0,\infty).
\]
Substituting the beta integral into the partial fraction expansion, we obtain \eqref{eq:positive-kernel}.
To include multiple roots, we fix \(\lambda_0\geq0\) and replace \(Q\) by \(Q_\varepsilon(v)=Q(v)+\varepsilon v\), where \(\varepsilon>0\).
This replacement preserves \eqref{eq:pencil-assumptions} and the leading coefficient, since \(N\geq2\).
For all but finitely many \(\varepsilon\), the roots of \(Q_\varepsilon+\lambda_0R\) are simple.
To see this, we put \(f(v)=Q(v)+\lambda_0R(v)\).
If \(f(v)+\varepsilon v\) has a multiple root \(\rho\), then \(\rho\ne0\) and \(\rho f'(\rho)-f(\rho)=0\).
The polynomial \(vf'(v)-f(v)\) has constant term \(-1\), so it has only finitely many roots, each determining one value of \(\varepsilon\).
The contour integral shows that the value of \(\As_+'(\lambda_0)\) for the pencil \(Q_\varepsilon+\lambda R\) converges to its value for the pencil \(Q+\lambda R\) as \(\varepsilon\downarrow0\).
On the right-hand side of \eqref{eq:positive-kernel}, the perturbed integrand is bounded by the unperturbed one, which has orders \(v^{m-3/2}\) at zero and \(v^{M-N-3/2}\) at infinity.
Dominated convergence proves \eqref{eq:positive-kernel} at \(\lambda_0\).
This argument also covers pencils in which \(Q_\lambda\) has a multiple root for every value of \(\lambda\).

Let \(q_N>0\) be the leading coefficient of \(Q\).
We put
\[
 \widehat Q(v)=q_N^{-1}v^NQ(1/v),\qquad
 \widehat R(v)=q_N^{-1}v^NR(1/v).
\]
These polynomials satisfy \eqref{eq:pencil-assumptions}.
For the pencil \(\widehat Q+\lambda\widehat R\), the same choice of square roots gives the numbers \(p_j^{-1}\).
We apply \eqref{eq:positive-kernel} to this pencil and substitute \(v=1/u\), which gives \eqref{eq:reciprocal-kernel}.
Both kernels are positive.
\end{proof}

By this lemma, we obtain the following proposition.
\begin{proposition}\label{thm:mellin}
Under \eqref{eq:pencil-assumptions}, we have
\begin{align}
 \int_0^\infty v^{-3/2}\left(\frac{R(v)}{Q(v)}\right)^\beta dv
 &=2\sin(\pi\beta)\int_0^\infty
       \lambda^{-\beta}\As_+'(\lambda) d\lambda,
 \label{eq:mellin-positive}\\
 \int_0^\infty v^{-1/2}\left(\frac{R(v)}{Q(v)}\right)^\beta dv
 &=2\sin(\pi\beta)\int_0^\infty
       \lambda^{-\beta}\As_-'(\lambda) d\lambda,
 \label{eq:mellin-reciprocal}
\end{align}
where \(1/(2m)<\Re\beta<1\) in \eqref{eq:mellin-positive} and \(1/(2(N-M))<\Re\beta<1\) in \eqref{eq:mellin-reciprocal}.
All integrals converge absolutely, and powers of positive real numbers are defined by the real logarithm.
\end{proposition}
\begin{proof}
We use the beta integral \cite[(5.12.3)]{DLMF} and the reflection formula \cite[(5.5.3)]{DLMF} in the form
\[
 \int_0^\infty\lambda^{-\beta}
     \frac{R(v)}{Q(v)+\lambda R(v)} d\lambda
 =\frac{\pi}{\sin(\pi\beta)}
        \left(\frac{R(v)}{Q(v)}\right)^\beta,
 \qquad 0<\Re\beta<1.
\]
For real \(\beta\), Tonelli's theorem applies to each nonnegative kernel.
The integrand of the source integral in \eqref{eq:mellin-positive} has orders \(v^{m\beta-3/2}\) at zero and \(v^{-(N-M)\beta-3/2}\) at infinity.
For the source integral in \eqref{eq:mellin-reciprocal}, the orders are \(v^{m\beta-1/2}\) at zero and \(v^{-(N-M)\beta-1/2}\) at infinity.
The stated bounds on \(\beta\) give the convergence of the source integrals.
For complex \(\beta\), we apply the same estimates with \(\Re\beta\) in place of \(\beta\) and obtain the absolute convergence of the source integrals.
Fubini's theorem and Lemma~\ref{lem:root-kernel} give both equalities.
\end{proof}

\Needspace{10\baselineskip}
The following lemma specifies the continuation of the target Euler integrals in the parameter \(\beta\).
\begin{lemma}\label{lem:euler-continuation}
Let \(0\leq\beta_0<1\) and \(\Omega=\{\beta\in\C:\Re\beta>\beta_0\}\).
Suppose that \(a,c,b_1,\ldots,b_n\) are holomorphic functions on \(\Omega\), with \(\Re a>0\), \(\Re c>0\), and \(c-a=1-\beta\).
Let \(x_j\in\C\setminus[1,\infty)\).
For \(\beta_0<\Re\beta<1\), the branch of
\[
 \FD^{(n)}\bigl(a(\beta);b_1(\beta),\ldots,b_n(\beta);
                    c(\beta);x_1,\ldots,x_n\bigr)
\]
is defined by \eqref{eq:euler}.
This branch extends holomorphically to \(\Omega\), including positive integer values of \(\beta\).
\end{lemma}
\begin{proof}
We use the logarithms of \(1-x_jt\) that vanish at \(t=0\).
We set
\[
 \psi(t,\beta)=t^{a(\beta)-1}
                 \prod_{j=1}^n(1-x_jt)^{-b_j(\beta)}.
\]
The function \(\psi\) is holomorphic near \(t=1\), locally uniformly in \(\beta\).
We expand \(\psi\) in powers of \(1-t\).
We fix a compact subset of \(\Omega\) and a small \(\varepsilon>0\), and in the integral over \([1-\varepsilon,1]\) we subtract sufficiently many Taylor terms from \(\psi\).
A term \(h_k(\beta)(1-t)^k\) contributes
\[
 h_k(\beta)\frac{\varepsilon^{k+1-\beta}}{k+1-\beta}
\]
to the integral over \([1-\varepsilon,1]\).
The remainder integral is holomorphic after sufficiently many subtractions, and the integral over \([0,1-\varepsilon]\) is holomorphic because \(\Re a>0\).
Thus the only possible poles of the unnormalized Euler integral are simple poles at \(\beta=1,2,\ldots\).
The normalizing factor is
\[
 \frac{\varGamma(c(\beta))}{\varGamma(a(\beta))\varGamma(1-\beta)}.
\]
The zeros of \(1/\varGamma(1-\beta)\) cancel all the poles of the unnormalized Euler integral.
The other gamma factors are holomorphic and finite under the assumptions on \(a\) and \(c\).
\end{proof}

\begin{remark}\label{rem:path-construction}
Suppose that a parametrization \(P_r\) on a real interval satisfies \(\mathcal N_2[P_r]=Q_0+\mu(r)R\) and agrees with a spectral factor at one endpoint of this interval.
On any interval where the linear factors of \(P_r\) over \(\C\) have the form \(1+p_jz\) with \(\Re p_j>0\), Lemma~\ref{lem:root-kernel} determines the sign of \(\mu'\) from the derivative of \(\As_+\) or \(\As_-\).
The parametrizations below have no poles on their specified real intervals.
In each case, we prove that \(P_r\) agrees with the spectral factor up to the other endpoint.
\end{remark}
\section{Quintic pencils with two squared quadratic factors}
\label{sec:quintic-two-fibers}
In this section, we derive a two-term transformation from a rational component of the curve defined by the norm equation for a quintic pencil.
We fix a real number \(\sigma\geq1\) and put
\begin{equation}\label{eq:quintic-pencil-data}
 \begin{split}
 B&=\frac{4\sigma^2(\sigma^2+\sigma+2)}{(\sigma+1)^3},\qquad
 e=\frac{8\sigma^4}{(\sigma+1)^3},\\
 Q_0(v)&=(1+v)(1+Bv+ev^2)^2=\sum_{j=0}^5q_jv^j,\qquad
 \Delta=\frac{(\sigma-1)^5}{(\sigma+1)^3}.
 \end{split}
\end{equation}
For the pencil \(Q_0+\mu v\), we have the identity
\begin{equation}\label{eq:quintic-two-fibers}
 Q_0(v)+\Delta v
 =(1+\sigma^2v)
 \left(1+\frac{4\sigma(2\sigma^2+\sigma+1)}{(\sigma+1)^3}v
             +\frac e\sigma v^2\right)^2.
\end{equation}
The values \(0\) and \(\Delta\) of the pencil parameter are distinct for \(\sigma>1\).
For example, at \(\sigma=2\) this identity is
\[
 (1+4v)\left(1+\tfrac{88}{27}v+\tfrac{64}{27}v^2\right)^2
 -(1+v)\left(1+\tfrac{128}{27}v+\tfrac{128}{27}v^2\right)^2
 =\frac v{27}.
\]

For \(r\ne0\), we define rational functions by
\begin{equation}\label{eq:quintic-parametrization}
 \begin{split}
 \tau(r)&=\frac{\sigma/r-r-2(\sigma+1)}{2\sigma},\qquad
 \zeta(r)=\frac{\sigma/r+r}{2},\\
 c(r)&=\frac{e^2\tau(r)^2-q_4}{2e},\qquad d(r)=e\tau(r),\\
 b(r)&=c(r)\tau(r)
       -\frac{e(\tau(r)-1)(\sigma\tau(r)-1)\zeta(r)}{2\sqrt2\,\sigma^2},\\
 a(r)&=\frac{q_3-c(r)^2+2e b(r)\tau(r)}{2e},\\
 \mu(r)&=a(r)^2-2b(r)-q_1,\\
 P_r(z)&=1+a(r)z+b(r)z^2+c(r)z^3+d(r)z^4+ez^5.
 \end{split}
\end{equation}
We use the positive square root of \(2\).

We put
\begin{equation}\label{eq:quintic-real-endpoint}
 \begin{split}
 q&=\sqrt e,\qquad h=\sqrt{B+2q},\qquad
 \tau_0=1+\frac{2h}{q},\qquad \omega_0=\sigma\tau_0+\sigma+1,\\
 r_0&=\frac{\sigma}{\sqrt{\omega_0^2+\sigma}+\omega_0},
 \end{split}
\end{equation}
where all square roots are positive.

We define the constant \(\alpha\) and the polynomial \(M\) by
\begin{equation}\label{eq:quintic-polynomial-data}
 \alpha=\frac{e(3-2\sqrt2)}{128},\qquad
 M(r)=\frac{r^8\mu(r)}{\alpha^2}.
\end{equation}
The polynomial \(M\) has degree \(16\) and satisfies \(M(0)=1\).
The Laurent expansion of \(a\) gives
\[
 a(r)=\alpha r^{-4}+O(r^{-3})\quad(r\to0),\qquad
 a(r)=\frac{e(3+2\sqrt2)}{128\sigma^4}r^4+O(r^3)
          \quad(r\to\infty).
\]
The exponents in the Laurent expansion of \(b\) lie between \(-3\) and \(3\).
Since \(\mu=a^2-2b-q_1\), these two facts give the assertions on \(M\).
We fix \(0<L\leq r_0\) and set
\begin{equation}\label{eq:quintic-argument-data}
 \begin{split}
 E&=\mu(L),\qquad H=\alpha/L^4,\qquad \eta=L^2/\sigma,\\
 W(t)&=\bigl(1+(B-2)t+(e-B+1)t^2\bigr)^2+Et(1-t)^4=\prod_{i=1}^5(1-x_it),\\
 F_L(u)&=\frac{M(Lu)-u^8M(L)}{1-u}
           =\prod_{j=1}^{15}(1-z_ju).
 \end{split}
\end{equation}
The numerator defining \(F_L\) vanishes at \(u=1\), and \(F_L(0)=1\).
Both \(W\) and \(F_L\) are positive on \([0,1]\), as shown in the proof of Theorem~\ref{thm:quintic-two-term}.
We use the logarithms of the linear factors of \(W\) and \(F_L\) that vanish at the origin.
The sums of these logarithms are the real logarithms of \(W\) and \(F_L\).
We use the real logarithm of \(H\).
For \(\Re\beta\geq1\), the target functions are the analytic continuations in \(\beta\) of their Euler integrals from \(1/8<\Re\beta<1\) with the specified argument branches.

\Needspace{16\baselineskip}
Then we have the following theorem.
\begin{theorem}\label{thm:quintic-two-term}
Suppose \(\sigma\geq1\) and \(0<L\leq r_0\), with the notation and branches of \eqref{eq:quintic-pencil-data}--\eqref{eq:quintic-argument-data}.
For \(\Re\beta>1/8\), we have
\begin{align}\label{eq:quintic-transformation}
 &LH^{2\beta}\FD^{(5)}\left(\beta+\tfrac12;\bv5;5\beta;x_1,\ldots,x_5\right)
 \notag\\
 &\quad=\frac{\pi\varGamma(8\beta-1)\varGamma(5\beta)}
 {\varGamma(\beta)\varGamma(7\beta)
  \varGamma(\beta+\tfrac12)\varGamma(4\beta-\tfrac12)}
 \notag\\
 &\qquad\times\left\{
 \FD^{(15)}\left(8\beta-1;\bv{15};7\beta;z_1,\ldots,z_{15}\right)
 \right.\notag\\
 &\hspace{40mm}\left.
 +\eta\frac{(8\beta-1)_2}{(7\beta)_2}
 \FD^{(15)}\left(8\beta+1;\bv{15};7\beta+2;z_1,\ldots,z_{15}\right)
 \right\}.
\end{align}
\end{theorem}
\begin{proof}
\emph{Coefficient comparison.}
We write \(P=1+az+bz^2+cz^3+dz^4+ez^5\) and compute
\begin{equation}\label{eq:quintic-norm}
 \begin{split}
 \mathcal N_2[P](v)
 &=1+(a^2-2b)v+(b^2+2d-2ac)v^2\\
 &\quad +(c^2-2bd+2ae)v^3+(d^2-2ce)v^4+e^2v^5.
 \end{split}
\end{equation}
We set \(\tau=d/e\) and \(Z=b-c\tau\).
The coefficient equations for \(v^4\) and \(v^3\) determine \(c\) and \(a\) as in \eqref{eq:quintic-parametrization}.
The remaining coefficient equation is
\begin{equation}\label{eq:quintic-sextic}
 \frac{8Z^2}{e^2}
 =\frac{(\tau-1)^2(\sigma\tau-1)^2}{\sigma^4}
       \bigl((\sigma\tau+\sigma+1)^2+\sigma\bigr).
\end{equation}
The quadratic factor on the right has distinct roots and is not a square in \(\C(\tau)\).
Thus the curve defined by the norm equation is irreducible.
Its function field is the function field of the conic
\[
 \zeta^2=(\sigma\tau+\sigma+1)^2+\sigma,\qquad
 Z=-\frac{e(\tau-1)(\sigma\tau-1)\zeta}{2\sqrt2\,\sigma^2}.
\]
The coordinate \(r=\zeta-(\sigma\tau+\sigma+1)\) gives the rational expressions in \eqref{eq:quintic-parametrization}.
The conic is nondegenerate, so \(\Ps^1\) is the normalization of the projective closure of the curve defined by the norm equation.
Substituting the coefficients of \(P_r\) into \eqref{eq:quintic-norm}, we obtain
\[
 \mathcal N_2[P_r](v)=Q_0(v)+\mu(r)v.
\]

\emph{Real path.}
For \(\mu\geq0\), we denote the roots of \(Q_0+\mu v\) by \(\rho_j\) and choose \(p_j=(-\rho_j)^{-1/2}\) with positive real parts.
The product of the numbers \(p_j\) is \(e\), since the square of this product is \(e^2\) and the roots occur in conjugate pairs together with negative real roots.
The polynomial \(\prod_j(1+p_jz)\) has real coefficients.
At \(\mu=0\), it is
\[
 (1+z)(1+hz+qz^2)^2.
\]
The coefficients of \((1+z)(1+hz+qz^2)^2\) satisfy \(d/e=\tau_0\) and \(b-c\tau_0<0\).
In fact, \(b=B+4q+2h\), \(c=B+4q+2hq\), and \(q\geq1\).

We put
\[
 \widehat Q(v)=e^{-2}v^5Q_0(1/v),\qquad
 \widehat R(v)=e^{-2}v^4.
\]
For the pencil defined by \(\widehat Q\) and \(\widehat R\), the numbers selected as in Section~\ref{sec:mellin} are \(p_j^{-1}\), and their sum is \(\tau=d/e\).
By Lemma~\ref{lem:root-kernel} applied to this pencil, we have
\[
 \frac{d\tau}{d\mu}>0,\qquad
 \tau(\mu)-\tau_0
 =\frac1{2\pi}\int_0^\infty v^{-3/2}
        \log\left(1+\mu\frac{\widehat R(v)}{\widehat Q(v)}\right) dv.
\]
Restricted to any fixed compact subinterval of \((0,\infty)\), the integral tends to infinity with \(\mu\).
Thus \(\tau\) increases from \(\tau_0\) to infinity.
The factors \(\tau-1\) and \(\sigma\tau-1\) remain positive.
Equation~\eqref{eq:quintic-sextic} therefore shows that \(Z=b-c\tau\) remains negative on the real path.
The positive coordinate \(r=\sqrt{(\sigma\tau+\sigma+1)^2+\sigma}-(\sigma\tau+\sigma+1)\) decreases from \(r_0\) to zero.
Consequently, \eqref{eq:quintic-parametrization} gives the spectral factor on the whole real path.
On this real path, we have
\[
 \sum_{j=1}^5p_j^{-1}=\frac{d(r)}e=\tau(r),\qquad
 -\tau'(r)=\frac1{2r^2}+\frac1{2\sigma}>0.
\]
Thus \(0<r\leq r_0\) gives the real path, and \(\mu(r)\) decreases strictly from infinity to zero.
More precisely, let \(\As_-(\mu)=\sum_jp_j^{-1}\) for \(Q_0+\mu v\).
The identity \(\As_-(\mu(r))=\tau(r)\) and Lemma~\ref{lem:root-kernel} give
\[
 \mu'(r)=\frac{\tau'(r)}{\As_-'(\mu(r))}<0.
\]
The denominator is finite and strictly positive at every finite \(\mu\geq0\).
In particular, \(E=\mu(L)\geq0\) and \(\mu'(L)\ne0\).

\emph{Mellin integral.}
We apply \eqref{eq:mellin-reciprocal} with \(Q=Q_0+Ev\) and \(R=v\).
The symmetric expression \(\As_-\) on the real path is \(\tau\).
For \(1/8<\Re\beta<1\), we put
\[
 J(\beta)=\int_0^\infty v^{-1/2}
       \left(\frac{v}{Q_0(v)+Ev}\right)^\beta dv
\]
and obtain
\[
 J(\beta)=2\sin(\pi\beta)\int_0^\infty
       \lambda^{-\beta}\frac{d\tau}{d\lambda} d\lambda.
\]
We set \(r=Lu\).
Since \(\mu(r)\) decreases strictly from infinity to zero on \(0<r\leq r_0\), the function \(\lambda(u)=\mu(Lu)-E\) decreases from infinity to zero on \(0<u\leq1\), and
\[
 \lambda(u)=H^2u^{-8}(1-u)F_L(u),\qquad
 -\frac{d}{du}\tau(Lu)
       =\frac{1+\eta u^2}{2Lu^2}.
\]
These identities give \(F_L(u)>0\) on \([0,1)\) and \(F_L(1)=-L\mu'(L)/H^2>0\).
Thus
\begin{equation}\label{eq:quintic-target-integral}
 J(\beta)=\frac{\sin(\pi\beta)}{LH^{2\beta}}
 \int_0^1u^{8\beta-2}(1-u)^{-\beta}F_L(u)^{-\beta}
                     (1+\eta u^2) du.
\end{equation}
On the source side, we put \(v=t/(1-t)\) and obtain
\begin{align*}
 J(\beta)
 &=\int_0^1t^{\beta-1/2}(1-t)^{4\beta-3/2}W(t)^{-\beta} dt\\
 &=\mathrm B(\beta+\tfrac12,4\beta-\tfrac12)
 \FD^{(5)}\left(\beta+\tfrac12;\bv5;5\beta;x_1,\ldots,x_5\right).
\end{align*}
The equality \(W(t)=(1-t)^5(Q_0(t/(1-t))+Et/(1-t))\) gives the positivity of \(W\) on \([0,1)\), and \(W(1)=e^2>0\).
At \(L=r_0\), we have \(E=0\), and the positivity of \(W\) and the inequality \(\mu'(L)\ne0\) remain valid.
The polynomial \(W\) then has degree four for \(\sigma>1\), and \(W=1\) for \(\sigma=1\).
We append zero arguments according to the convention in Section~\ref{cd:preliminaries}.
Thus the two expressions for \(J(\beta)\) also hold at the endpoint \(L=r_0\), at which the curve \(C_E\) is singular.
Apply \eqref{eq:euler} to the two terms in \eqref{eq:quintic-target-integral}.
By \cite[(5.12.1), (5.5.3)]{DLMF}, the beta factors satisfy
\[
 \frac{\mathrm B(8\beta+1,1-\beta)}{\mathrm B(8\beta-1,1-\beta)}
       =\frac{(8\beta-1)_2}{(7\beta)_2},
\]
and
\[
 \frac{\sin(\pi\beta)\mathrm B(8\beta-1,1-\beta)}
      {\mathrm B(\beta+\tfrac12,4\beta-\tfrac12)}
 =\frac{\pi\varGamma(8\beta-1)\varGamma(5\beta)}
 {\varGamma(\beta)\varGamma(7\beta)
  \varGamma(\beta+\tfrac12)\varGamma(4\beta-\tfrac12)}.
\]
This proves \eqref{eq:quintic-transformation} for \(1/8<\Re\beta<1\).
The source integral is holomorphic for \(\Re\beta>1/8\).
Since \(F_L>0\) on \([0,1]\), none of the arguments \(z_j\) lies in \([1,\infty)\).
In each target function, the parameters \(a\) and \(c\) of \eqref{eq:euler} satisfy \(c-a=1-\beta\) and \(\Re a,\Re c>0\) on this half-plane.
By Lemma~\ref{lem:euler-continuation}, both target functions are holomorphic there.
The gamma factors and the ratio \((8\beta-1)_2/(7\beta)_2\) have no poles there, so the identity theorem gives \eqref{eq:quintic-transformation} on the stated half-plane.
\end{proof}

\Needspace{18\baselineskip}
At \(\sigma=1\), we obtain the following specialization.
\begin{corollary}\label{cor:quintic-five-four}
Suppose \(\sigma=1\), \(0<L\leq5\sqrt2-7\), and \(\Re\beta>1/8\).
With \(E,H,\eta,z_1,\ldots,z_{15}\) defined by \eqref{eq:quintic-argument-data} at \(B=2\) and \(e=1\), we have
\begin{align}\label{eq:quintic-specialization}
 &LH^{2\beta}{}_5F_4\left(\begin{matrix}
 \beta+\tfrac12,\ \beta-\tfrac18,\ \beta+\tfrac18,
       \ \beta+\tfrac38,\ \beta+\tfrac58\\
 \beta+\tfrac15,\ \beta+\tfrac25,\ \beta+\tfrac35,\ \beta+\tfrac45
 \end{matrix};-\frac{256E}{3125}\right)\notag\\
 &\quad=\frac{\pi\varGamma(8\beta-1)\varGamma(5\beta)}
 {\varGamma(\beta)\varGamma(7\beta)
  \varGamma(\beta+\tfrac12)\varGamma(4\beta-\tfrac12)}\notag\\
 &\qquad\times\left\{
 \FD^{(15)}\left(8\beta-1;\bv{15};7\beta;z_1,\ldots,z_{15}\right)
 \right.\notag\\
 &\hspace{40mm}\left.
 +\eta\frac{(8\beta-1)_2}{(7\beta)_2}
 \FD^{(15)}\left(8\beta+1;\bv{15};7\beta+2;z_1,\ldots,z_{15}\right)
 \right\}.
\end{align}
The \({}_5F_4\) function is continued from zero along the negative real axis.
The other branches are those of Theorem~\ref{thm:quintic-two-term}.
\end{corollary}
\begin{proof}
We have \(Q_0(v)=(1+v)^5\) and \(W(t)=1+Et(1-t)^4\).
For \(|256E/3125|<1\), expand \(W(t)^{-\beta}\) in the source integral.
After division by \(\mathrm B(\beta+\tfrac12,4\beta-\tfrac12)\), the coefficient of \((-E)^n\) is
\[
 \frac{(\beta)_n(\beta+\tfrac12)_n(4\beta-\tfrac12)_{4n}}
      {(5\beta)_{5n}n!}.
\]
We split the Pochhammer symbols by the multiplication formula \cite[(5.5.6)]{DLMF} and obtain the stated \({}_5F_4\) series.
The source integral gives the continuation of the \({}_5F_4\) function for \(E\geq0\).
Apply Theorem~\ref{thm:quintic-two-term}.
\end{proof}

\begin{remark}\label{rem:quintic-source-reduction}
The known Euler--Pfaff substitution \cite[(7)]{ErnstKarlsson2024} gives
\begin{align*}
 &\FD^{(5)}\left(\beta+\tfrac12;\bv5;5\beta;x_1,\ldots,x_5\right)\\
 &\quad=(1-x_5)^{-\beta-1/2}
 \FD^{(4)}\left(\beta+\tfrac12;\bv4;5\beta;
 \frac{x_1-x_5}{1-x_5},\ldots,\frac{x_4-x_5}{1-x_5}\right).
\end{align*}
This identity is the case in which the sum of the parameters \(b_j\) of \eqref{eq:euler} equals \(c\).
For the branches on the right, use the image of \(0\leq t\leq1\) under
\[
 u=\frac{(1-x_5)t}{1-x_5t}.
\]
The positivity of \(W\) gives \(x_5\notin[1,\infty)\), so the denominator does not vanish for \(0\leq t\leq1\).
We put \(Y_i=(x_i-x_5)/(1-x_5)\) and transport the logarithms of the linear factors by
\[
 \log(1-Y_i u)=\log(1-x_it)-\log(1-x_5t),
 \qquad i=1,\ldots,4.
\]
The logarithm in the prefactor is the value of \(\log(1-x_5t)\) at \(t=1\).
The remaining powers in the Euler integral are transported along the path \(x_i\mapsto s x_i\), \(0\leq s\leq1\), which starts from \(x_1=\cdots=x_5=0\).
These choices of branches specify the continued right-hand side even when some \(Y_i\) lies in \([1,\infty)\).
\end{remark}
\section{Sextic pencils with two factorizable fibers}
\label{sec:sextic}
In this section, we construct a rational component of the curve defined by the norm equation for a sextic pencil, together with the real path on this component.
We fix \(\sigma\geq1\) and put
\begin{equation}\label{eq:sextic-data}
 \begin{split}
 A&=\frac{\sigma(5\sigma^4+8\sigma^3+22\sigma^2+8\sigma+5)}{(\sigma+1)^4},\\
 B&=\frac{4\sigma^3(5\sigma^2+2\sigma+5)}{(\sigma+1)^4},\qquad
 F=\frac{16\sigma^5}{(\sigma+1)^4},\\
 H(v)&=1+Av+Bv^2+Fv^3,\qquad
 \Delta=\frac{(\sigma-1)^6}{(\sigma+1)^4},\\
 \widetilde B(v)&=1+
 \frac{4\sigma^2(3\sigma^2+2\sigma+3)}{(\sigma+1)^4}v
 +\frac{16\sigma^4}{(\sigma+1)^4}v^2.
 \end{split}
\end{equation}
For the pencil \(H(v)^2+\mu v\), we have the identity
\begin{equation}\label{eq:sextic-two-fibers}
 H(v)^2+\Delta v=(1+v)(1+\sigma^2v)\widetilde B(v)^2.
\end{equation}
For \(\sigma>1\), the values \(0\) and \(\Delta\) of the pencil parameter are distinct.
At \(\sigma=2\), the identity is
\[
 \left(1+\tfrac{506}{81}v+\tfrac{928}{81}v^2+\tfrac{512}{81}v^3\right)^2+\frac{v}{81}
 =(1+v)(1+4v)\left(1+\tfrac{304}{81}v+\tfrac{256}{81}v^2\right)^2.
\]

We set
\begin{equation}\label{eq:sextic-conic-data}
 U=\frac{256\sigma^8}{(\sigma+1)^6},\qquad
 \nu=\frac{4096\sigma^9}{(\sigma+1)^8},\qquad q=\sqrt\nu>0.
\end{equation}
For \(r\ne0\), we define rational functions by
\begin{equation}\label{eq:sextic-parametrization}
 \begin{split}
 e(r)&=\frac{q}{2\sqrt5}(r^{-1}-r),\qquad
 w(r)=\frac q2(r^{-1}+r),\\
 c(r)&=\frac{-e(r)(e(r)^2+4BF)+(e(r)^2-U)w(r)}{8F^2},\\
 d(r)&=\frac{e(r)^2-2BF}{2F},\qquad
 b(r)=\frac{B^2+2AF-d(r)^2+2c(r)e(r)}{2F},\\
 a(r)&=\frac{4F+2AB-c(r)^2+2b(r)d(r)}{2e(r)},\\
 \mu(r)&=a(r)^2-2b(r)-2A,\\
 P_r(z)&=1+a(r)z+b(r)z^2+c(r)z^3+d(r)z^4+e(r)z^5+Fz^6.
 \end{split}
\end{equation}
We extend these functions across their removable singularities.
All square roots of constants in this section are positive.

We define
\begin{equation}\label{eq:sextic-endpoint}
 \begin{split}
 D_\sigma&=5\sigma^2+6\sigma+5,\qquad
 Z=\frac{\sqrt5}{4\sqrt\sigma}
          (\sigma+1+\sqrt{D_\sigma}),\\
 r_*&=\frac1{\sqrt{1+Z^2}+Z},\qquad
 D_0=\frac2{\sqrt{5\sigma}},\qquad
 \alpha=\frac{8(25-11\sqrt5)\sigma^{5/2}}{125(\sigma+1)^4}.
 \end{split}
\end{equation}

We denote the spectral factor of \(H(-z^2)\), with constant term one, by
\[
 S_\sigma(z)=1+a_1z+b_1z^2+fz^3,\qquad f=\sqrt F>0.
\]
We have \(a_1,b_1>0\), since the real linear factors and the real quadratic factors of \(S_\sigma\) have positive coefficients.
We put
\begin{equation}\label{eq:sextic-start}
 e_0=2b_1f,\qquad
 r_{\mathrm{start}}
 =\frac{\sqrt{5e_0^2+\nu}-\sqrt5\,e_0}{q}
 =\frac{q}{\sqrt{5e_0^2+\nu}+\sqrt5\,e_0}.
\end{equation}
The endpoint \(r_{\mathrm{start}}\) corresponds to the polynomial \(H^2\) at \(\mu=0\).
The point \(r_*\) corresponds to the factorizable fiber in \eqref{eq:sextic-two-fibers}.
In the proof of Theorem~\ref{thm:sextic-two-term}, we show that \(r_{\mathrm{start}}>r_*\) for \(\sigma>1\) and \(r_{\mathrm{start}}=r_*\) for \(\sigma=1\).

The functions \(a,c,e\) are odd Laurent polynomials in \(r\), and \(b,d\) are even Laurent polynomials.
By \(U^2\nu=256F^5\), we see that the apparent pole at \(e=0\) in the expression for \(a\) cancels.
The Laurent expansion of \(a\) gives
\[
 \begin{gathered}
 a(r)=\alpha r^{-5}+O(r^{-3})\quad(r\to0),\\
 a(r)=\frac{8(25+11\sqrt5)\sigma^{5/2}}{125(\sigma+1)^4}r^5
                   +O(r^3)\quad(r\to\infty).
 \end{gathered}
\]
The exponents in the Laurent expansion of \(b\) lie between \(-4\) and \(4\).
Consequently
\begin{equation}\label{eq:sextic-M}
 M(u)=\frac{u^5\mu(\sqrt u)}{\alpha^2}
\end{equation}
is a polynomial of degree ten with \(M(0)=1\).
The polynomial \(M\) does not depend on the choice of \(\sqrt u\).
We fix \(0<L\leq r_{\mathrm{start}}\) and put
\begin{equation}\label{eq:sextic-arguments}
 \begin{split}
 E&=\mu(L)\geq0,\qquad C=\alpha/L^5,\qquad Q(v)=H(v)^2+Ev,\\
 T(t)&=(1-t)^3H\left(\frac{t}{1-t}\right),\qquad
 W(t)=T(t)^2+Et(1-t)^5=\prod_{i=1}^6(1-x_it),\\
 V_L(t)&=\frac{M(L^2t)-t^5M(L^2)}{1-t}
            =\prod_{j=1}^9(1-z_jt).
 \end{split}
\end{equation}
Both \(W\) and \(V_L\) are positive on \([0,1]\), as shown in the proof of Theorem~\ref{thm:sextic-two-term}.
We use the logarithms of the linear factors of \(W\) and \(V_L\) that vanish at the origin.
The sums of these logarithms are the real logarithms of \(W\) and \(V_L\).
We use the real logarithm of \(C\).
For \(\Re\beta\geq1\), the target functions are the analytic continuations in \(\beta\) of their Euler integrals from \(1/10<\Re\beta<1\) with the specified argument branches.

Then we have the following theorem.
\begin{theorem}\label{thm:sextic-two-term}
Suppose \(\sigma\geq1\) and \(0<L\leq r_{\mathrm{start}}\), with the notation and branches of \eqref{eq:sextic-data}--\eqref{eq:sextic-arguments}.
For \(\Re\beta>1/10\), we have
\begin{align}\label{eq:sextic-transformation}
 &\frac{LC^{2\beta}}{D_0}
 \FD^{(6)}\left(\beta+\tfrac12;\bv6;6\beta;x_1,\ldots,x_6\right)
 \notag\\
 &\quad=\frac{\pi\varGamma(6\beta)}
 {\varGamma(\beta)\varGamma(\beta+\tfrac12)\varGamma(4\beta+\tfrac12)}
 \notag\\
 &\qquad\times\left\{
 \FD^{(9)}\left(5\beta-\tfrac12;\bv9;4\beta+\tfrac12;z_1,\ldots,z_9\right)
 \right.\notag\\
 &\hspace{35mm}\left.
 +L^2\frac{5\beta-\tfrac12}{4\beta+\tfrac12}
 \FD^{(9)}\left(5\beta+\tfrac12;\bv9;4\beta+\tfrac32;z_1,\ldots,z_9\right)
 \right\}.
\end{align}
\end{theorem}
\begin{proof}
\emph{Coefficient comparison.}
We write \(P=1+az+bz^2+cz^3+dz^4+ez^5+Fz^6\) and compute
\begin{align*}
 \mathcal N_2[P](v)
 ={}&1+(a^2-2b)v+(b^2+2d-2ac)v^2\\
 &+(c^2+2ae-2bd-2F)v^3
 +(d^2+2bF-2ce)v^4\\
 &+(e^2-2dF)v^5+F^2v^6.
\end{align*}
The coefficient equations for \(v^5,v^4,v^3\) determine \(d,b,a\) in that order when \(e\ne0\).
After we substitute the resulting values of \(d,b,a\), the coefficient equation for \(v^2\) is equivalent to
\begin{equation}\label{eq:sextic-component}
 (4BFe+4F^2c-e^3)G(c,e)=0,
\end{equation}
where
\[
 G(c,e)=16F^4c^2+(16BF^3e+4F^2e^3)c+16AF^3e^2+4BFe^4-64F^5-e^6.
\]
As a quadratic polynomial in \(c\), \(G\) has the discriminant
\[
 16F^4\{5e^6-8BFe^4+16F^2(B^2-4AF)e^2+256F^5\}.
\]
For the constants \(A,B,F\) of \eqref{eq:sextic-data}, the expression in braces equals
\begin{equation}\label{eq:sextic-discriminant-factor}
 (e^2-U)^2(5e^2+\nu).
\end{equation}
Since \(\nu>0\), the polynomial \(5e^2+\nu\) has distinct roots.
Thus \(G\) is irreducible over \(\C(e)\), and the function field of the component \(G=0\) is that of the conic \(w^2=5e^2+\nu\).
Solving the quadratic equation for \(c\) gives the expression in \eqref{eq:sextic-parametrization}.
The coordinate \(r=(w-\sqrt5\,e)/q\) gives the expressions for \(e\) and \(w\) in \eqref{eq:sextic-parametrization}.
Thus the normalization of the projective closure of the component \(G=0\) has genus zero.
Substituting the coefficients of \(P_r\) into \(\mathcal N_2[P]\), we obtain
\begin{equation}\label{eq:sextic-norm}
 \mathcal N_2[P_r](v)=H(v)^2+\mu(r)v.
\end{equation}

\emph{Real path.}
We set
\[
 g=\frac{2\sigma\sqrt{D_\sigma}}{(\sigma+1)^2},\qquad
 k=\frac{4\sigma^2}{(\sigma+1)^2}.
\]
At \(\mu=\Delta\), the spectral factor of \(H(-z^2)^2-\Delta z^2\) is
\begin{equation}\label{eq:sextic-endpoint-factor}
 P_*(z)=(1+z)(1+\sigma z)(1+gz+kz^2)^2.
\end{equation}
The linear factors of \(P_*\) over \(\C\) have the form \(1+p_jz\) with \(\Re p_j>0\), since \(g,k>0\).
The coefficient of \(z^5\) in \(P_*\) is
\[
 e_* =\frac{16\sigma^4}{(\sigma+1)^4}
             (\sigma+1+\sqrt{D_\sigma})>\sqrt U.
\]
Substitute \eqref{eq:sextic-endpoint} into \eqref{eq:sextic-parametrization} to obtain \eqref{eq:sextic-endpoint-factor}.
For this substitution, we use
\[
 \frac{e(r_*)}F=\frac{\sigma+1+\sqrt{D_\sigma}}\sigma,\qquad
 w(r_*)=\frac{16\sigma^4(5\sigma+5+\sqrt{D_\sigma})}{(\sigma+1)^4}.
\]

For every \(\mu\geq0\), the polynomial \(H^2+\mu v\) is positive on \([0,\infty)\), so \(H(-z^2)^2-\mu z^2\) admits a spectral factor.
At \(\mu=0\), this spectral factor is \(S_\sigma^2\).
We write \(S_\sigma=(1+pz)(1+hz+k_1z^2)\), with \(p,h,k_1>0\).
This factorization also includes the case in which all three roots of \(S_\sigma\) are real.
Since \(a_1=p+h\), \(b_1=k_1+ph\), and \(f=pk_1\), we have
\[
 a_1b_1-f=h(k_1+p^2+ph)>0.
\]
The factor \(4BFe+4F^2c-e^3\) in \eqref{eq:sextic-component} has the value \(8f^4(f-a_1b_1)\ne0\) at \(\mu=0\).
Hence \(G=0\) holds near \(\mu=0\) and, by analyticity of the coefficients of the spectral factor, for every \(\mu\geq0\).

The identity \(\mathcal N_2[S_\sigma]=H\) gives
\[
 a_1^2-2b_1=A,\qquad b_1^2-2a_1f=B.
\]
Consequently,
\begin{equation}\label{eq:sextic-start-margin}
 e_0^2=4BF+8a_1f^3>4BF,\qquad
 \frac{4BF}{U}
 =1+\frac{4(\sigma^2+1)}{(\sigma+1)^2}>1.
\end{equation}
Thus \(e_0>\sqrt U\), including the case \(\sigma=1\).

We denote the coefficient of \(z^5\) on the real path by \(e(\mu)\).
By \eqref{eq:reciprocal-kernel}, we have
\[
 \frac{e'(\mu)}F
 =\frac1{2\pi}\int_0^\infty
        \frac{v^{1/2}}{H(v)^2+\mu v} dv>0
 \qquad(\mu\geq0).
\]
This integral is finite, including at \(\mu=0\).
Integrating this kernel in \(\mu\) from \(0\), we obtain
\[
 \frac{e(\mu)-e_0}{F}
 =\frac1{2\pi}\int_0^\infty v^{-1/2}
       \log\left(\frac{H(v)^2+\mu v}{H(v)^2}\right) dv.
\]
Integrating the same kernel from \(\Delta\), we obtain
\[
 \frac{e(\mu)-e_*}{F}
 =\frac1{2\pi}\int_0^\infty v^{-1/2}
       \log\left(\frac{H(v)^2+\mu v}{H(v)^2+\Delta v}\right) dv.
\]
We restrict the integral for \((e(\mu)-e_0)/F\) to a fixed compact subinterval of \((0,\infty)\).
This restricted integral tends to infinity as \(\mu\) tends to infinity.
Thus \(e(\mu)\) increases from \(e_0\) to infinity as \(\mu\) ranges over \([0,\infty)\).

For \(e\geq e_0>\sqrt U\), the two roots of \(G\) as a polynomial in \(c\) are distinct.
For \(w<0\), the expression for \(c\) in \eqref{eq:sextic-parametrization} gives a negative root.
If a real polynomial has constant term one and all roots in the left half-plane, then its coefficients are positive, since its real linear factors and real quadratic factors have positive coefficients.
Hence the real path lies on the branch with \(w>0\) in \eqref{eq:sextic-parametrization} for every \(\mu\geq0\).
On this branch, we have \(w=\sqrt{5e^2+\nu}\), and
\[
 r=\frac{w-\sqrt5\,e}{q}>0,\qquad
 \frac{dr}{de}=-\frac{\sqrt5\,r}{w}<0.
\]
As \(\mu\) ranges from zero to infinity, the coordinate \(r\) decreases from \(r_{\mathrm{start}}\) to zero.
Thus \(0<r\leq r_{\mathrm{start}}\) gives the whole real path for \(\mu\geq0\), and
\[
 \mu(r_{\mathrm{start}})=0,\qquad
 \lim_{r\downarrow0}\mu(r)=\infty.
\]
Since \(\mu(r_*)=\Delta\), we have \(r_{\mathrm{start}}>r_*\) for \(\sigma>1\).
At \(\sigma=1\), we have \(S_1=(1+z)^3\), \(e_0=6\), and
\[
 r_{\mathrm{start}}=r_*=\frac{7-3\sqrt5}{2}.
\]

The symmetric expression \(\As_-\) on the real path equals \(e(r)/F\), and we have
\begin{equation}\label{eq:sextic-reciprocal-sum}
 \frac{e(r)}F=D_0(r^{-1}-r),\qquad
 -\frac{d}{dr}\frac{e(r)}F=D_0(r^{-2}+1)>0.
\end{equation}
Let \(\As_-(\mu)=\sum_jp_j^{-1}\) for \(H^2+\mu v\).
Differentiating \(\As_-(\mu(r))=e(r)/F\) gives
\[
 \mu'(r)=\frac{-D_0(r^{-2}+1)}{\As_-'(\mu(r))}<0,
\]
because the denominator is finite and strictly positive by Lemma~\ref{lem:root-kernel}.
This formula also holds at \(r=r_{\mathrm{start}}\).
Thus \(0<L\leq r_{\mathrm{start}}\) gives \(E=\mu(L)\geq0\) and \(\mu'(L)\ne0\).

\emph{Mellin integral.}
We apply \eqref{eq:mellin-reciprocal} with \(R=v\) and \(Q=H^2+Ev\).
For \(1/10<\Re\beta<1\), we put \(r=L\sqrt t\).
Then
\[
 \lambda(t)=\mu(L\sqrt t)-E
     =C^2t^{-5}(1-t)V_L(t),\qquad
 -\frac{d}{dt}\frac{e(L\sqrt t)}F
     =\frac{D_0}{2L}t^{-3/2}(1+L^2t).
\]
The function \(\lambda\) decreases from infinity to zero on \(0<t\leq1\).
Thus \(V_L(t)>0\) for \(0\leq t<1\) and \(V_L(1)=-L\mu'(L)/(2C^2)>0\).
The source integral becomes
\begin{align*}
 &\int_0^\infty v^{-1/2}\left(\frac{v}{Q(v)}\right)^\beta dv\\
 &\qquad=\frac{D_0}{LC^{2\beta}}\sin(\pi\beta)
 \int_0^1t^{5\beta-3/2}(1-t)^{-\beta}
        V_L(t)^{-\beta}(1+L^2t) dt.
\end{align*}
On the other hand, \(v=t/(1-t)\) gives
\begin{align*}
 &\int_0^\infty v^{-1/2}\left(\frac{v}{Q(v)}\right)^\beta dv\\
 &\qquad=\mathrm B(\beta+\tfrac12,5\beta-\tfrac12)
 \FD^{(6)}\left(\beta+\tfrac12;\bv6;6\beta;x_1,\ldots,x_6\right).
\end{align*}
The polynomial \(W\) is positive on \([0,1)\) by the positivity of \(Q\), and \(W(1)=F^2>0\).
Apply \eqref{eq:euler} to the two terms of the target integral.
By \cite[(5.12.1), (5.5.3)]{DLMF}, the ratio of their beta factors is \((5\beta-\tfrac12)/(4\beta+\tfrac12)\), and
\[
 \frac{\sin(\pi\beta)\mathrm B(5\beta-\tfrac12,1-\beta)}
 {\mathrm B(\beta+\tfrac12,5\beta-\tfrac12)}
 =\frac{\pi\varGamma(6\beta)}
 {\varGamma(\beta)\varGamma(\beta+\tfrac12)\varGamma(4\beta+\tfrac12)}.
\]
This proves \eqref{eq:sextic-transformation} for \(1/10<\Re\beta<1\).
The source integral is holomorphic for \(\Re\beta>1/10\).
Since \(V_L>0\) on \([0,1]\), none of the arguments \(z_j\) lies in \([1,\infty)\).
Both target functions satisfy the assumptions of Lemma~\ref{lem:euler-continuation} on the half-plane \(\Re\beta>1/10\).
The gamma factors and the ratio \((5\beta-\tfrac12)/(4\beta+\tfrac12)\) also have no poles there.
The identity theorem gives \eqref{eq:sextic-transformation} on the stated half-plane.
\end{proof}

At \(\sigma=1\), we obtain the following specialization.
\begin{corollary}\label{cor:sextic-five-four}
Under the assumptions of Theorem~\ref{thm:sextic-two-term} with \(\sigma=1\), we have
\begin{align}\label{eq:sextic-specialization}
 &\frac{LC^{2\beta}}{D_0}{}_5F_4\left(\begin{matrix}
 \beta-\tfrac1{10},\ \beta+\tfrac1{10},\ \beta+\tfrac3{10},
 \ \beta+\tfrac12,\ \beta+\tfrac7{10}\\
 \beta+\tfrac16,\ \beta+\tfrac13,\ \beta+\tfrac23,\ \beta+\tfrac56
 \end{matrix};-\frac{3125E}{46656}\right)\notag\\
 &\quad=\frac{\pi\varGamma(6\beta)}
 {\varGamma(\beta)\varGamma(\beta+\tfrac12)\varGamma(4\beta+\tfrac12)}\notag\\
 &\qquad\times\left\{
 \FD^{(9)}\left(5\beta-\tfrac12;\bv9;4\beta+\tfrac12;z_1,\ldots,z_9\right)
 \right.\notag\\
 &\hspace{35mm}\left.
 +L^2\frac{5\beta-\tfrac12}{4\beta+\tfrac12}
 \FD^{(9)}\left(5\beta+\tfrac12;\bv9;4\beta+\tfrac32;z_1,\ldots,z_9\right)
 \right\}.
\end{align}
Here we specialize at \(\sigma=1\) both the constants and the polynomials that determine the arguments.
We continue the \({}_5F_4\) function from zero along the negative real axis.
\end{corollary}
\begin{proof}
We have \(H(v)=(1+v)^3\) and \(W(t)=1+Et(1-t)^5\).
Expanding the source integral near \(E=0\) and dividing by its beta factor, we obtain the general term
\[
 \frac{(-E)^n}{n!}
 \frac{(\beta)_n(\beta+\tfrac12)_n(5\beta-\tfrac12)_{5n}}
 {(6\beta)_{6n}}.
\]
By the multiplication formula \cite[(5.5.6)]{DLMF}, the factors \((\beta)_n\) and \((\beta+\tfrac12)_n\) cancel against the denominator.
This cancellation gives the stated \({}_5F_4\) series.
Continue the \({}_5F_4\) function along \(E\geq0\) and apply Theorem~\ref{thm:sextic-two-term}.
\end{proof}

We use additional upper parameters equal to \(-1\) to represent the polynomial factors in the target integrals.
\begin{remark}
\label{rem:single-density-targets}
Under the assumptions of Theorem~\ref{thm:quintic-two-term} and with its branches, we have \(\eta=L^2/\sigma>0\).
Fact~\ref{fact:negative-parameters} gives
\begin{align}
\label{eq:quintic-single-target}
&\FD^{(15)}\left(8\beta-1;\bv{15};7\beta;z_1,\ldots,z_{15}\right)\notag\\
&\quad+\eta\frac{(8\beta-1)_2}{(7\beta)_2}
\FD^{(15)}\left(8\beta+1;\bv{15};7\beta+2;z_1,\ldots,z_{15}\right)\notag\\
&\quad=\FD^{(17)}\left(8\beta-1;\bv{15},-1,-1;7\beta;
z_1,\ldots,z_{15},\sqrt{-1}\sqrt\eta,-\sqrt{-1}\sqrt\eta\right).
\end{align}
The two added factors have product \(1+\eta u^2\) on the integration interval.
Under the assumptions of Theorem~\ref{thm:sextic-two-term} and with its branches, we have
\begin{align}
\label{eq:sextic-single-target}
&\FD^{(9)}\left(5\beta-\tfrac12;\bv9;4\beta+\tfrac12;z_1,\ldots,z_9\right)\notag\\
&\quad+L^2\frac{5\beta-\tfrac12}{4\beta+\tfrac12}
\FD^{(9)}\left(5\beta+\tfrac12;\bv9;4\beta+\tfrac32;z_1,\ldots,z_9\right)\notag\\
&\quad=\FD^{(10)}\left(5\beta-\tfrac12;\bv9,-1;4\beta+\tfrac12;
z_1,\ldots,z_9,-L^2\right).
\end{align}
The added factor is \(1+L^2t\).
Both equalities hold first in the strips in which the Euler integrals converge and then on the half-planes of the respective theorems by Lemma~\ref{lem:euler-continuation}.
\end{remark}

\section{Norm equations and hyperelliptic periods}
\label{sec:coefficient-periods}
In this section, we determine the normalizations of the curves defined by the norm equations and construct algebraic correspondences that relate their hyperelliptic integrals.
\subsection{Normalization of the curves defined by the norm equation}
In this subsection, we determine the normalizations of the two selected curves defined by the norm equations.
We use the notation of \eqref{eq:quintic-pencil-data} and \eqref{eq:sextic-data} in the corresponding cases.
Then we have the following proposition.
\begin{proposition}\label{geom:cover-degeneration}
Suppose that \(\sigma\geq1\).
For the quintic curve defined by the norm equation, the normalization of its projective closure is isomorphic to \(\Ps^1\).
For the sextic component \(G=0\) in \eqref{eq:sextic-component}, the normalization of its projective closure is isomorphic to \(\Ps^1\).
Before specializing the coefficients to the two families, we obtain double covers by eliminating the other coefficients.
Each cover has genus two when its defining polynomial of degree six is squarefree.
For the families in \eqref{eq:quintic-pencil-data} and \eqref{eq:sextic-data}, we remove the squared factors and obtain the conics
\begin{equation}\label{geom:two-conics}
 \zeta^2=(\sigma\tau+\sigma+1)^2+\sigma,
 \qquad w^2=5e^2+\nu.
\end{equation}
Here \(\tau=d/e\) in the quintic case, and \(e\) is the coefficient of \(z^5\) in the sextic case.
By using the rational coordinates of the corresponding main theorems, we have
\begin{equation}\label{geom:trace-densities}
 \begin{aligned}
 \As_-(\mu(r))
 &=\frac{\sigma/r-r-2(\sigma+1)}{2\sigma},
 &-\frac{d}{dr}\As_-(\mu(r))
 &=\frac1{2r^2}+\frac1{2\sigma},\\
 \As_-(\mu(r))
 &=D_0(r^{-1}-r),
 &-\frac{d}{dr}\As_-(\mu(r))
 &=D_0(r^{-2}+1),
 \end{aligned}
\end{equation}
where the first row concerns the quintic case and the second row concerns the sextic case.
\end{proposition}
\begin{proof}
We first keep the quintic coefficients \(q_2,q_3,q_4,e\) independent and put \(Z=b-cd/e\).
By eliminating \(c\) and \(a\) from the coefficient equations in \eqref{eq:quintic-norm}, we obtain
\begin{equation}\label{geom:generic-quintic-cover}
 \begin{aligned}
 8e^4Z^2=D_5(d),\qquad
 D_5(d)={}&d^6-q_4d^4+(4e^2q_3-q_4^2)d^2-16e^4d\\
 &+q_4^3-4e^2q_3q_4+8e^4q_2.
 \end{aligned}
\end{equation}
If \(D_5\) is squarefree, the double cover has six branch points.
We use the coordinate \(\tau=d/e\) on \(\Ps^1\).
A regular differential invariant under \(Z\mapsto-Z\) descends to \(\Ps^1\) and hence vanishes.
Every regular differential therefore has the form \(\phi(\tau)d\tau/Z\) with \(\phi\in\C(\tau)\).
Regularity at the finite points forces \(\phi\) to be a polynomial, and regularity at infinity gives \(\deg\phi\leq1\).
Thus \(d\tau/Z\) and \(\tau d\tau/Z\) form a basis, and the genus is two.
For the coefficients in \eqref{eq:quintic-pencil-data}, we have
\[
 e^{-6}D_5(e\tau)
 =\frac{(\tau-1)^2(\sigma\tau-1)^2}{\sigma^4}
   \bigl((\sigma\tau+\sigma+1)^2+\sigma\bigr).
\]
Removing the squared factors in the function field gives the first conic in \eqref{geom:two-conics}.
The discriminant of its quadratic polynomial in \(\tau\) is \(-4\sigma^3\ne0\).

For the sextic component, we keep \(A,B,F\) independent and set
\[
 D_6(e)=5e^6-8BFe^4+16F^2(B^2-4AF)e^2+256F^5.
\]
The discriminant of \(G\) with respect to \(c\) is \(16F^4D_6(e)\).
If \(D_6\) is squarefree, the double cover again has six branch points and genus two.
For the coefficients in \eqref{eq:sextic-data}, we have
\[
 D_6(e)=(e^2-U)^2(5e^2+\nu).
\]
Removing the squared factor gives the second conic in \eqref{geom:two-conics}.
The discriminant of its quadratic polynomial in \(e\) is \(-20\nu\ne0\).

For the first conic, we put \(r=\zeta-(\sigma\tau+\sigma+1)\).
For the second conic, we put \(r=(w-\sqrt5e)/\sqrt\nu\).
These coordinates give the parametrizations in the two main theorems.
On the real paths, the coefficient ratios \(d/e\) and \(e/F\) equal the sums of the reciprocals of the numbers \(p_j\) in the quintic and sextic cases, respectively.
Differentiating these ratios gives \eqref{geom:trace-densities}.
\end{proof}

\begin{remark}\label{geom:stable-chart-scope}
The calculation of the normalizations in Proposition~\ref{geom:cover-degeneration} concerns the quintic curve defined by the norm equation and the sextic component \(G=0\).
The proofs of Theorems~\ref{thm:quintic-two-term} and \ref{thm:sextic-two-term} use Lemma~\ref{lem:root-kernel} to continue the real paths along the stated real intervals.
On these intervals, we have
\[
 \mu'(r)=
 \frac{\dfrac{d}{dr}\As_-(\mu(r))}
      {\As_-'(\mu(r))}<0.
\]
The denominator is finite and positive even when \(Q_{\mu(r)}\) has multiple roots.
Thus the map \(r\mapsto\mu(r)\) has no critical point on either of the stated real intervals.
It does not follow from the double covers of genus two in the proof of Proposition~\ref{geom:cover-degeneration} that every polynomial pencil satisfying \(Q_\mu(v)>0\) for \(v\geq0\) admits a rational coordinate on the curve defined by the norm equation.
\end{remark}

\subsection{Changes of the variable and the generators of the pencils}
In this subsection, we compare the quintic and sextic pencils for \(\sigma>1\) with their specializations at \(\sigma=1\), including the fibers at infinity.
We homogenize each pencil to its fixed degree.
After homogenization, we allow a projective change of the variable and an invertible linear change of the two generators.
Then we have the following proposition.
\begin{proposition}\label{prop:fd-fiber-obstruction}
For every \(\sigma>1\), the quintic pencil in \eqref{eq:quintic-pencil-data} cannot be identified with \((1+v)^5+\mu v\) by a projective change of the variable together with an invertible linear change of the two generators.
For every \(\sigma>1\), the sextic pencil in \eqref{eq:sextic-data} cannot be identified with \((1+v)^6+\mu v\) by a projective change of the variable together with an invertible linear change of the two generators.
\end{proposition}
\begin{proof}
For the quintic coefficients, we compute
\begin{equation}\label{geom:quintic-fiber-witness}
 \begin{aligned}
 B^2-4e
 &=\frac{16\sigma^4(\sigma-1)^2(\sigma^2+2\sigma+2)}{(\sigma+1)^6}>0,\\
 1-B+e
 &=\frac{(\sigma-1)^2(4\sigma+1)}{(\sigma+1)^2}>0.
 \end{aligned}
\end{equation}
The quadratic factor \(1+Bv+ev^2\) of \(Q_0\) has two distinct negative roots, neither equal to \(-1\).
Thus the fiber \(\mu=0\) has root multiplicities \(2+2+1\).

For the sextic coefficients, we compute
\begin{equation}\label{geom:sextic-fiber-witness}
 \operatorname{disc}_vH
 =\frac{16\sigma^8(\sigma-1)^6
 (125\sigma^4+400\sigma^3+678\sigma^2+400\sigma+125)}{(\sigma+1)^{14}}>0.
\end{equation}
The cubic \(H\) has three distinct real roots.
Since its coefficients are positive, all three roots are negative.
Thus the fiber \(\mu=0\) of \(H^2+\mu v\) has root multiplicities \(2+2+2\).

For \(N=5,6\), we put \(P_N(v,\mu)=(1+v)^N+\mu v\).
For each \(\mu\), a multiple finite root of \(P_N(\cdot,\mu)\) is nonzero and satisfies
\[
 v\partial_vP_N-P_N=(1+v)^{N-1}((N-1)v-1)=0.
\]
At \(v=-1\), the value of the pencil parameter is \(\mu=0\), and the fiber has one root of multiplicity \(N\).
At \(v=1/(N-1)\), the value of the pencil parameter is \(-N^N/(N-1)^{N-1}\).
The second derivative of \(P_N\) with respect to \(v\) is nonzero there, so this fiber has one double root and \(N-2\) simple roots.
The fiber at infinity is the homogenization of \(v\), with multiplicities \((N-1)+1\).
Every other fiber has \(N\) simple roots.
Neither \(2+2+1\) for \(N=5\) nor \(2+2+2\) for \(N=6\) occurs in this list.
Projective changes of the variable preserve root multiplicities, and changes of the two generators permute the fibers.
Hence neither pair of pencils can be identified by the stated changes.
\end{proof}

\begin{remark}\label{geom:non-equivalence-scope}
Proposition~\ref{prop:fd-fiber-obstruction} concerns only the changes of the variable and the two generators specified before its statement, applied to the homogenized pencils.
It does not classify algebraic substitutions of higher degree or transformations of the associated hypergeometric functions.
\end{remark}
\subsection{A correspondence from the norm identity}
In this subsection, for a curve defined by the norm equation, we express the trace of a differential in terms of power sums of the roots.
We fix a smooth connected projective curve \(\mathcal B\) over \(\C\) and put \(K=\C(\mathcal B)\).
We fix \(Q_0\in\C[v]\) of degree \(N\geq2\), with \(Q_0(0)=1\), and a nonconstant function \(\mu\in K\).
We fix \(P(z)\in K[z]\) of degree \(N\), with \(P(0)=1\), satisfying
\begin{equation}\label{norm:general-identity}
 P(z)P(-z)=Q_0(-z^2)-\mu z^2.
\end{equation}
For every integer \(m\geq1\), we define the power sum \(s_m\in K\) by summing \(z^m\) over all \(N\) roots of \(P\), with multiplicities.
Then we have the following proposition.
\begin{proposition}\label{prop:norm-trace-principle}
Let \(E\in\C\) satisfy the following conditions: \(Q_E(v)=Q_0(v)+Ev\) is squarefree, and \(\mu-E\) is not a square in \(K\).
Let \(\mathcal C\) and \(\mathcal T\) be the smooth projective models of
\[
 y^2=Q_E(v),\qquad t^2=\mu-E,
\]
respectively.
Let \(\mathcal D\) be the disjoint union of the normalized projective components of the reduced curve defined by \(P(z)=0\) that dominate \(\mathcal T\).
The projection \(\pi:\mathcal D\to\mathcal T\) has total degree \(N\).
The formulas
\begin{equation}\label{norm:general-correspondence}
 v=-z^2,\qquad y=zt
\end{equation}
give a morphism \(f:\mathcal D\to\mathcal C\), whose restriction to every component is dominant.
For every integer \(k\geq0\), we have the identity of meromorphic differentials
\begin{equation}\label{norm:general-odd-trace}
 \operatorname{Tr}_{\pi}f^*\left(\frac{v^k dv}{y}\right)
 =\frac{2(-1)^{k+1}}{(2k+1)t} ds_{2k+1}.
\end{equation}
For \(0\leq k<g=\lfloor(N-1)/2\rfloor\), the differentials \(v^k dv/y\) form a basis of the regular differentials on \(\mathcal C\), and their traces are regular on \(\mathcal T\).
These traces change sign under the involution \(t\mapsto-t\) of \(\mathcal T\).
\end{proposition}
\begin{proof}
We put \(F(z)=Q_0(-z^2)-\mu z^2\).
A repeated nonzero root of \(F\) would determine a constant value of the pencil parameter from \(vQ_0'(v)-Q_0(v)=0\).
The polynomial \(vQ_0'(v)-Q_0(v)\) has constant term \(-1\), so there are only finitely many such values.
Since \(\mu\) is nonconstant, the polynomial \(F\) is separable over \(K\).
The identity \eqref{norm:general-identity} implies that \(P\) is separable.
Thus the reduced curve defined by \(P(z)=0\) has total degree \(N\) over \(\mathcal T\).
On the curve defined by \(P(z)=0\), we have
\[
 Q_E(-z^2)=Q_0(-z^2)-Ez^2=(\mu-E)z^2=(zt)^2.
\]
A constant root \(z\) is nonzero because \(P(0)=1\).
The norm identity would then make \(\mu\) constant.
Hence \(v=-z^2\) is nonconstant on every component.
The rational maps to \(\mathcal C\) given by \eqref{norm:general-correspondence} extend to the projective normalizations of the components, and each component dominates \(\mathcal C\).

On each component of \(\mathcal D\), we compute
\[
 f^*\left(\frac{v^k dv}{y}\right)
 =\frac{2(-1)^{k+1}}{t}z^{2k} dz
 =\frac{2(-1)^{k+1}}{(2k+1)t} d(z^{2k+1}).
\]
The field trace commutes with \(d\) in characteristic zero.
Taking the sum over all components of \(\mathcal D\) proves \eqref{norm:general-odd-trace}.
The trace of a regular differential under a finite morphism is regular.
In local coordinates \(u=s^e\), summing a regular expansion in \(s\) keeps only the terms \(s^{e\ell-1}ds\), which become multiples of \(u^{\ell-1}du\), with \(\ell\geq1\).
The differentials \(v^k dv/y\) on \(\mathcal C\) are regular at finite points.
At infinity, their orders are \(2g-2-2k\) for odd \(N\) and \(g-1-k\) at both points for even \(N\).
The defining polynomial of \(\mathcal C\) has degree \(N\).
Thus the curve \(\mathcal C\) has genus \(g\), and these \(g\) independent differentials form a basis of the regular differentials on \(\mathcal C\).
Since each \(s_m\) lies in \(K\), changing the sign of \(t\) changes the sign of the right-hand side of \eqref{norm:general-odd-trace}.
\end{proof}

\begin{corollary}\label{norm:normalized-zero}
Under the assumptions of Proposition~\ref{prop:norm-trace-principle}, let \(b\in\mathcal B\) satisfy \(\mu(b)=E\).
The coefficients and the roots of \(P\) extend holomorphically near \(b\).
For every \(m\geq1\), the differential \(ds_m/t\) is regular at every point of \(\mathcal T\) over \(b\).
\end{corollary}
\begin{proof}
Comparing leading coefficients in \eqref{norm:general-identity} shows that the leading coefficient of \(P\) is constant and nonzero.
Each root of \(P\) is integral over the local ring at \(b\), since the polynomial on the right-hand side of \eqref{norm:general-identity} has a constant nonzero leading coefficient.
The coefficients of \(P\) are therefore integral and belong to \(K\), so they extend across \(b\), since \(\mathcal B\) is smooth.
The polynomial \(Q_E(-z^2)\) has distinct nonzero roots, so the roots of \(P\) have local holomorphic branches \(z_j\) near \(b\).
Differentiating the equations \(Q_0(-z_j^2)=\mu z_j^2\) and using \(d\mu=2t dt\), we obtain
\[
 dz_j=-\frac{z_j}{2\{Q_0'(-z_j^2)+\mu\}} d\mu,
 \qquad
 \frac{ds_m}{t}
 =-m\sum_j\frac{z_j^m}{Q_0'(-z_j^2)+\mu} dt.
\]
The denominators are nonzero at \(\mu=E\).
The second expression is regular at every zero of \(t\) on \(\mathcal T\).
\end{proof}
\begin{remark}
For a multiple zero of \(\mu-E\), the function \(t\) need not be a local parameter.
\end{remark}

\begin{remark}\label{norm:rank-scope}
The rank of the traces of the regular differentials on \(\mathcal C\) requires a separate computation.
For example, we take
\[
 P_r(z)=1+rz+z^4,\qquad Q_0(v)=(1+v^2)^2,\qquad \mu=r^2,\qquad E=1.
\]
The curve \(\mathcal C\) has genus one, the curve \(\mathcal T\) defined by \(t^2=r^2-1\) has genus zero, and \(s_1=0\).
Every component of \(\mathcal D\) dominates \(\mathcal C\), but every regular differential on \(\mathcal C\) has zero trace.
\end{remark}

\subsection{A condition for rational curves defined by the norm equation}
In this subsection, we give a sufficient condition for a component of the curve defined by the norm equation to be rational, assuming that the function field of the component has the form stated in the following lemma.
Then we have the following lemma.
\begin{lemma}\label{norm:rational-selection}
Suppose that a component of the curve defined by the norm equation has function field \(\C(x)(\sqrt{D(x)})\), where \(D\in\C[x]\) is nonzero.
We write \(D=A^2D_{\mathrm{sf}}\), where \(D_{\mathrm{sf}}\) retains precisely the factors of odd multiplicity.
If \(\deg D_{\mathrm{sf}}\leq2\), the normalization of the component is rational.
\end{lemma}
\begin{proof}
We replace \(\sqrt D\) by \(A\sqrt{D_{\mathrm{sf}}}\) in the function field.
If \(D_{\mathrm{sf}}\) is constant, the component has function field \(\C(x)\).
If the degree of \(D_{\mathrm{sf}}\) is one or two, we obtain a nondegenerate conic over \(\C\).
Each case gives a rational normalization.
\end{proof}
\begin{remark}\label{norm:selection-stability}
This condition applies to a component whose function field has the form stated in Lemma~\ref{norm:rational-selection}.
For a real Mellin integral, we separately identify a real interval on which \(P\) is the spectral factor.
We also determine the range of \(\mu\) on this interval and whether \(\mu\) increases or decreases there, and we prove that the derivative of \(\mu\) is nonzero at each finite endpoint.
For example, \(P_r=1+rz+z^2\) has positive norm \(1+(r^2-2)v+v^2\) on \(v\geq0\) for \(r\leq-\sqrt2\).
For these values of \(r\), the roots of \(P_r\) lie in the right half-plane, so the rationality of this curve defined by the norm equation does not by itself select a real branch on which all roots of \(P_r\) lie in the left half-plane.
\end{remark}
\subsection{Correspondences and two Abelian integrals}
\label{subsec:period-correspondence}
In this subsection, we construct algebraic correspondences for the exponent \(\beta=1/2\) and compute the traces of two regular differentials.
We use the quintic or sextic pencil and its notation from Theorem~\ref{thm:quintic-two-term} or Theorem~\ref{thm:sextic-two-term}, respectively.
For the algebraic correspondence, we now fix \(E\in\C\).
We return to the real paths in Corollary~\ref{cor:two-real-abelian-integrals}.
We put
\[
 C_E:\quad y^2=Q_E(v),\qquad
 Q_E(v)=Q_0(v)+Ev,
\]
where \(Q_0=H^2\) in the sextic case.
For the quintic and sextic cases, respectively, we put
\[
 \begin{aligned}
 S_E(r)&=M(r)-Er^8/\alpha^2,&
 T_E&:\quad \xi^2=S_E(r),\\
 S_E(x)&=M(x)-Ex^5/\alpha^2,&
 T_E&:\quad \xi^2=S_E(x).
 \end{aligned}
\]
We use the smooth projective models of these curves when \(Q_E\) and \(S_E\) are squarefree.
For each fixed \(\sigma\geq1\), only finitely many values of \(E\) violate this condition.
In fact, a multiple root of \(Q_E\) is a root of \(vQ_0'(v)-Q_0(v)\), whose constant term is \(-1\).
A multiple root of \(S_E\) is a critical point of the nonconstant rational function \(\mu\), away from its poles.

For each pencil, we write \(z_1(r),\ldots,z_N(r)\) for the roots of \(P_r\) and put \(s_3(r)=\sum_jz_j(r)^3\).
Here \(z_j(r)\) are roots of \(P_r\), but the numbers \(z_j\) in the transformation formulas are Lauricella arguments.
We define the polynomials \(B_5\) and \(B_6\) by
\[
 B_5(r)=\frac{2r^4}{3\alpha}\frac{ds_3}{dr},\qquad
 B_6(r^2)=\frac{r^4}{3\alpha}\frac{ds_3}{dr}
\]
for the quintic and sextic pencils, respectively.
The second expression is even in \(r\).
The coefficient expansions following Theorem~\ref{thm:period-correspondence} show that these expressions are polynomials in \(r\) and \(x=r^2\), respectively.

Then we have the following theorem.
\begin{theorem}\label{thm:period-correspondence}
Suppose that \(\sigma\geq1\), and that \(Q_E\) and \(S_E\) are squarefree.
For the quintic pencil, there is an algebraic correspondence
\[
 C_E\xleftarrow{\ p\ }D_E\xrightarrow{\ q\ }T_E
\]
with \(g(C_E)=2\), \(g(T_E)=7\), \(\deg p=16\), and \(\deg q=5\), whose traces satisfy
\[
 q_*p^*\left(\frac{dv}{y}\right)
 =-\frac{r^2+r^4/\sigma}{\alpha\xi} dr,
 \qquad
 q_*p^*\left(\frac{v dv}{y}\right)=B_5(r)\frac{dr}{\xi}.
\]
For the sextic pencil, there is an algebraic correspondence of the same form with \(g(C_E)=2\), \(g(T_E)=4\), \(\deg p=10\), and \(\deg q=6\), whose traces satisfy
\[
 q_*p^*\left(\frac{dv}{y}\right)
 =-\frac{D_0x(1+x)}{\alpha\xi} dx,
 \qquad
 q_*p^*\left(\frac{v dv}{y}\right)=B_6(x)\frac{dx}{\xi}.
\]
In both cases, the correspondence induces a surjective homomorphism
\[
 \Psi=p_*q^*:\operatorname{Jac}(T_E)\longrightarrow\operatorname{Jac}(C_E).
\]
Here \(D_E\) is the disjoint union of the compact normalizations of all components of the correspondence, and the degrees and traces include all components.
\end{theorem}

We define the coefficients \(\gamma_j\), \(-3\leq j\leq3\), by
\[
\begin{aligned}
 \gamma_{-3}&=\frac{3\sqrt2-4}{32},&
 \gamma_{-2}&=-\frac{3(\sigma+1)(3\sqrt2-4)}{16\sigma},\\
 \gamma_{-1}&=
 \frac{24(\sqrt2-2)(\sigma^2+1)+(57\sqrt2-84)\sigma}{32\sigma^2},&
 \gamma_0&=\frac{2\sigma^3+3\sigma^2+3\sigma+2}{2\sigma^3},\\
 \gamma_1&=
 \frac{24(\sqrt2+2)(\sigma^2+1)+(57\sqrt2+84)\sigma}{32\sigma^3},&
 \gamma_2&=\frac{3(\sigma+1)(4+3\sqrt2)}{16\sigma^3},\\
 \gamma_3&=\frac{4+3\sqrt2}{32\sigma^3}.
\end{aligned}
\]
We define the coefficients \(c_j\), \(j\in\{-3,-1,1,3\}\), by
\[
\begin{aligned}
 c_{-3}&=\frac{D_0^3(7-3\sqrt5)}8,\\
 c_{-1}&=\frac{D_0^3(-21+3\sqrt5)}8
             -\frac{3BD_0}{2F}+\frac{3\sqrt5UD_0}{8F^2},\\
 c_1&=\frac{D_0^3(21+3\sqrt5)}8
             +\frac{3BD_0}{2F}+\frac{3\sqrt5UD_0}{8F^2},\\
 c_3&=-\frac{D_0^3(7+3\sqrt5)}8.
\end{aligned}
\]
The coefficient expansions of \(B_5\) and \(B_6\) are
\[
 B_5(r)=\frac2{3\alpha}\sum_{j=-3}^{3}j\gamma_jr^{j+3},\qquad
 B_6(x)=\frac{-c_{-3}-c_{-1}x/3+c_1x^2/3+c_3x^3}{\alpha}.
\]
The constant \(\alpha\) in each polynomial is the constant of the corresponding pencil.

\begin{proof}
We use the norm identity
\[
 P_r(z)P_r(-z)=Q_0(-z^2)-\mu(r)z^2.
\]
First, we consider the quintic pencil.
We define \(D_E\) by \(P_r(z)=0\) over \(T_E\), and put
\[
 q(r,\xi,z)=(r,\xi),\qquad
 p(r,\xi,z)=\left(-z^2,\frac{\alpha z\xi}{r^4}\right).
\]
Since \(P_r(0)=1\), the coordinate \(z\) is nonzero.
On \(D_E\), the norm identity gives
\[
 Q_E(-z^2)=z^2(\mu(r)-E)=\frac{\alpha^2z^2\xi^2}{r^8},
\]
so \(p\) takes values in \(C_E\).
The rational maps extend to morphisms on the compact normalizations.
Both projections are nonconstant on each component.
In fact, a constant value of \(z\) would give \(Q_0(-z^2)-\mu(r)z^2=0\) for all \(r\), which contradicts the nonconstancy of \(\mu\) and \(Q_0(0)=1\).
The projection \(q\) has total degree \(5\).
For a fixed generic nonzero \(z\), the polynomial \(r^4P_r(z)\) has degree \(8\) in \(r\), with nonzero constant and leading coefficients.
For a generic point \((v,y)\) of \(C_E\), each of the two choices \(z=\pm\sqrt{-v}\) gives eight points, so \(p\) has total degree \(16\).

We denote the roots of \(P_r\) by \(z_1,\ldots,z_5\) and put \(s_k(r)=\sum_jz_j^k\).
Vieta's formulas give
\[
 s_1=-\tau,\qquad
 s_3=-\tau^3+\frac{3(\tau-1)(\sigma\tau-1)\zeta}{2\sqrt2\,\sigma^2}
     =\sum_{j=-3}^{3}\gamma_jr^j.
\]
Writing \(t=\alpha\xi/r^4\), we have \(v=-z^2\) and \(y=zt\).
Hence
\[
 \frac{dv}{y}=-\frac{2dz}{t},\qquad
 \frac{v dv}{y}=\frac{2z^2 dz}{t}.
\]
Summing over the roots gives
\[
 q_*p^*\left(\frac{dv}{y}\right)
 =-\frac{2r^4}{\alpha\xi} ds_1,
 \qquad
 q_*p^*\left(\frac{v dv}{y}\right)
 =\frac{2r^4}{3\alpha\xi} ds_3.
\]
The constant coefficient of \(B_5\) is \((4-3\sqrt2)/(16\alpha)\ne0\).
The first trace has zero constant coefficient.
The polynomial numerators of the two traces have degrees \(4\) and \(6\), respectively.
Thus the two traces are linearly independent regular differentials on \(T_E\).

Next, we consider the sextic pencil.
Since \(P_{-r}(z)=P_r(-z)\), we put \(x=r^2\), \(h=z/r\), and \(\Pi_x(h)=P_r(rh)\).
The polynomial \(\Pi_x\) has coefficients in \(\C(x)\).
We define \(D_E\) by \(\Pi_x(h)=0\) over \(T_E\), and put
\[
 q(x,\xi,h)=(x,\xi),\qquad
 p(x,\xi,h)=\left(-xh^2,\frac{\alpha h\xi}{x^2}\right).
\]
The norm identity gives \(Q_E(-xh^2)=\alpha^2h^2\xi^2/x^4\), so \(p\) takes values in \(C_E\).
The projection \(q\) has total degree \(6\).
The polynomial \(r^5P_r(z)\) has degree \(10\) in \(r\) for generic nonzero \(z\).
The simultaneous sign change \((r,z)\mapsto(-r,-z)\) identifies the two choices of \(z=\pm\sqrt{-v}\), so \(p\) has total degree \(10\).

We use the same notation \(s_k(r)\) for the sums of the \(k\)-th powers of the six roots of \(P_r\).
Newton's identities give
\[
 s_3(r)=\frac{7e(r)^3-12BFe(r)-3(e(r)^2-U)w(r)}{8F^3}
       =\sum_{j\in\{-3,-1,1,3\}}c_jr^j.
\]
Consequently, the roots \(h_j=z_j(r)/r\) of \(\Pi_x\) satisfy
\[
 \sum_jh_j=D_0(1-x^{-1}),\qquad
 \sum_jh_j^3=c_{-3}x^{-3}+c_{-1}x^{-2}+c_1x^{-1}+c_3.
\]
Using the expression \(p(x,\xi,h)=\bigl(-xh^2,\alpha h\xi/x^2\bigr)\), we obtain
\[
 \begin{aligned}
 \frac{dv}{y}&=-\frac{x^2}{\alpha\xi}(h dx+2x dh),\\
 \frac{v dv}{y}&=\frac{x^3}{\alpha\xi}(h^3 dx+2xh^2 dh).
 \end{aligned}
\]
Summing over the roots gives the stated sextic traces.
The constant coefficient of \(B_6\) is \(-c_{-3}/\alpha\ne0\).
The first trace has zero constant coefficient.
The polynomial numerators of the two traces have degrees \(2\) and \(3\), respectively.
Thus the two traces are linearly independent regular differentials on \(T_E\).

Finally, we consider the induced homomorphism of Jacobians.
By pullback under \(q\) and pushforward under \(p\), we obtain the homomorphism \(\Psi=p_*q^*\) on divisor classes of degree zero; see \cite[Corollary~6.3]{Milne1986Jacobian}.
We identify the cotangent spaces of the Jacobians with the spaces of regular differentials; see \cite[Propositions~2.1--2.2]{Milne1986Jacobian}.
We compute the cotangent map of \(\Psi\) on an open set where the points of each fiber of \(q\) are distinct.
Let \(A,A_0\) be points of \(T_E\).
We represent the class \(\Psi([A-A_0])\) by the sum of the images under \(p\) of the points of \(q^{-1}(A)\), minus the corresponding sum for \(q^{-1}(A_0)\).
By differentiating the Abelian integrals of a regular differential \(\omega\) on \(C_E\), we obtain the sum of \(p^*\omega\) over these points.
Therefore, the cotangent map is \(\Psi^*=q_*p^*\).
This equality extends across the branch points, since for every regular differential \(\omega\) on \(C_E\), both \(\Psi^*\omega\) and \(q_*p^*\omega\) are regular differentials on \(T_E\).
The differentials \(dv/y\) and \(v dv/y\) form a basis of the regular differentials on \(C_E\), and their traces are linearly independent.
Hence \(\Psi^*\) is injective, so the image of \(\Psi\) has dimension \(2\) and equals \(\operatorname{Jac}(C_E)\).
\end{proof}

\subsection{Composition and induced polarizations}
\label{subsec:polarized-composition}
We compute the composition of the homomorphism in Theorem~\ref{thm:period-correspondence} with its adjoint.
We put
\[
 J_C=\operatorname{Jac}(C_E),\qquad
 J_T=\operatorname{Jac}(T_E),\qquad
 f=\Psi^\dagger:J_C\longrightarrow J_T.
\]
We denote the canonical principal polarizations by \(\lambda_C,\lambda_T\), and their classes by \([\Theta_C],[\Theta_T]\).
Pullback and pushforward are adjoint for these polarizations; see \cite[\S2, (2.1)--(2.3), and \S4, (4.6)]{KumarMukamel2016Correspondences}.
Thus \(f=q_*p^*\).
We use \(p_*,q_*\) for traces when they act on differentials.

We compute sums of odd powers of roots over the points above a fixed source point, using the possible choices of signs.
For generic \(\mu\), each polynomial \(P\) satisfying the norm identity has exactly one root in each pair of opposite roots of the right-hand side of the norm identity.
For generic nonzero \(z\), we write \(r_i(z)\) for the values of the parameter satisfying \(P_{r_i(z)}(z)=0\), counted with multiplicity.
For each positive odd integer \(\ell\), we write \(s_\ell(r)\) for the sum of the \(\ell\)-th powers of the roots of \(P_r\), counted with multiplicity.
The fixed leading coefficient fixes the product of the signs.
In the quintic case, the map \(r\mapsto\mu(r)\) has degree \(16\), and the formula \(r=\zeta-\sigma\tau-\sigma-1\) recovers \(r\) from the coefficients.
Hence the curve defined by the norm equation realizes all sixteen choices of signs.
Fixing one chosen root \(z\) leaves eight choices, and each other root occurs four times with each sign.
Thus \(\sum_i s_\ell(r_i(z))=8z^\ell\) for every positive odd \(\ell\).

For the sextic pencil, we put \(s^2=\mu\ne0\), \(H_s(z)=H(-z^2)+sz\), and denote the roots of \(H_s\) by \(w_1,\ldots,w_6\).
Newton's identities give \(\sum_iw_i=\sum_iw_i^3=0\).
The polynomial \(H_s\) has no zero or opposite roots, since \(H_s(0)=1\) and \(H_s(z)-H_s(-z)=2sz\).
The selected factor \(P\) has leading coefficient \(F\), opposite to the leading coefficient of \(H_s\), so \(P\) is obtained from \(H_s\) by changing the signs of an odd number of roots.
We put \(\mathcal L=4BFe+4F^2c-e^3\).
The coefficient identities give
\[
 s_3-\frac14s_1^3=-\frac{3\mathcal L}{4F^3}.
\]
Changing the signs of one or five roots gives \(\mathcal L=0\).
If we change the signs of three roots \(w_i,w_j,w_k\), then \(s_3-\frac14s_1^3=6(w_i+w_j)(w_j+w_k)(w_k+w_i)\ne0\).
The factorization of the coefficient equation in \eqref{eq:sextic-component} then gives \(G=0\).
Thus the twenty choices obtained by changing exactly three signs belong to the selected component \(G=0\).
The formulas
\[
 w=\frac{8F^2c+e(e^2+4BF)}{e^2-U},\qquad
 r=\frac{w-\sqrt5e}{q}
\]
recover \(r\) generically, and \(\deg\mu(r)=20\), so all twenty choices occur.
We obtain ten choices by requiring \(w_1=z\) to be a root of \(P\).
Each other root occurs four times with the positive sign and six times with the negative sign, so
\[
 \sum_i s_\ell(r_i(z))
 =12z^\ell-2\sum_{j=1}^6w_j^\ell
 =12z^\ell\qquad(\ell=1,3).
\]
The quotient by the simultaneous sign change accounts for the factor two in the trace in the reverse direction.
These sums over choices of signs give the integers \(16\) and \(12\) multiplying the identity in the two compositions.

Then we have the following theorem.
\begin{theorem}\label{thm:polarized-composition}
Suppose that \(\sigma\geq1\), and that \(Q_E,S_E\) are squarefree.
For the correspondences of Theorem~\ref{thm:period-correspondence}, we have
\begin{equation}\label{eq:polarized-composition}
 \Psi f=[m]_{J_C},\qquad
 m=\begin{cases}16&\text{for the quintic pencil},\\
                 12&\text{for the sextic pencil}.
   \end{cases}
\end{equation}
Consequently,
\begin{equation}\label{eq:polarized-pullback}
 f^*[\Theta_T]=m[\Theta_C],\qquad
 \Pi=\frac1m f\Psi\in\operatorname{End}^0(J_T),\qquad
 \Pi^2=\Pi^\dagger=\Pi.
\end{equation}
The degrees and traces include all components of \(D_E\).
\end{theorem}
\begin{proof}
We compute the cotangent map
\[
 (\Psi f)^*=p_*q^*q_*p^*
\]
on the basis \(\omega_0=dv/y,\ \omega_1=v dv/y\) of \(H^0(C_E,\Omega_{C_E}^1)\).
For generic nonzero \(z\), we put
\[
 F_z(r)=
 \begin{cases}r^4P_r(z)&\text{for the quintic pencil},\\
               r^5P_r(z)&\text{for the sextic pencil}
 \end{cases}
 =\sum_{j=0}^{n_F} A_j(z)r^j,
\]
where \(n_F=8\) or \(10\), respectively.
We use the same notation \(r_i(z)\) for all roots of \(F_z\), and put
\[
 R_j(z)=\sum_i r_i(z)^j,\qquad
 u_j=\frac{A_j(z)}{A_0(z)},\qquad
 v_j=\frac{A_{n_F-j}(z)}{A_{n_F}(z)}\quad(1\leq j\leq3).
\]
The constant and leading coefficients of \(F_z\) are nonzero multiples of \(z\).
Newton's identities for the roots and their reciprocals give
\begin{equation}\label{eq:polarized-reverse-newton}
\begin{aligned}
 R_{-1}&=-u_1,&R_{-2}&=u_1^2-2u_2,&
 R_{-3}&=-u_1^3+3u_1u_2-3u_3,\\
 R_1&=-v_1,&R_2&=v_1^2-2v_2,&
 R_3&=-v_1^3+3v_1v_2-3v_3,\qquad R_0=n_F.
\end{aligned}
\end{equation}
Each of the functions \(u_j,v_j\) is a polynomial in \(z\) of degree at most \(j\).
We put
\[
 \mathcal H_\ell(z)=\sum_i s_\ell(r_i(z)),\qquad \ell=1,3,
\]
where \(s_\ell(r)\) is the sum of the \(\ell\)-th powers of the roots of \(P_r\).
Substituting the coefficient formulas from \eqref{eq:quintic-parametrization} and \eqref{eq:sextic-parametrization} into \eqref{eq:polarized-reverse-newton}, we obtain
\begin{equation}\label{eq:polarized-inverse-sums}
\begin{array}{c|ccc}
 &n_F&\mathcal H_1(z)&\mathcal H_3(z)\\ \hline
 \text{quintic}&8&8z&8z^3\\
 \text{sextic}&10&12z&12z^3.
\end{array}
\end{equation}
For \(\mathcal H_1\), we use \(s_1=-\tau\) and \(s_1=-e/F\) for the quintic and sextic pencils, respectively.
For \(\mathcal H_3\), we use
\[
 \mathcal H_3=
 \begin{cases}
  \displaystyle\sum_{j=-3}^3\gamma_jR_j&\text{for the quintic pencil},\\
  c_{-3}R_{-3}+c_{-1}R_{-1}+c_1R_1+c_3R_3&\text{for the sextic pencil}.
 \end{cases}
\]
The coefficients of \(1,z,z^2,z^3\) in \(\mathcal H_3\) are \(0,0,0,8\) for the quintic pencil and \(0,0,0,12\) for the sextic pencil.
We now apply Proposition~\ref{prop:norm-trace-principle} to the two differentials.
On the curve defined by \(P(z)=0\), \eqref{norm:general-odd-trace} gives
\[
 q^*(q_*p^*\omega_k)
 =\frac{2(-1)^{k+1}z}{(2k+1)y} ds_{2k+1},\qquad k=0,1,
\]
where we use the cover with \(x=r^2,z=rh\) in the sextic case.
For each of the choices \(z=\pm\sqrt{-v}\), we sum over all \(r_i(z)\) and use \(dv=-2z dz\).
In the quintic case, the two choices give sixteen points of \(D_E\).
In the sextic case, the map \((r,z)\mapsto(-r,-z)\) identifies the twenty points on the cover in pairs, so we divide the sum by two.
Putting \(\delta=1\) or \(2\), respectively, we obtain
\[
 p_*q^*q_*p^*\omega_k
 =\frac{(-1)^k}{(2k+1)\delta}
  \bigl(\mathcal H_{2k+1}'(z)+\mathcal H_{2k+1}'(-z)\bigr)\omega_0.
\]
Here the primes indicate that we differentiate with respect to the argument before evaluating at \(z\) or \(-z\).
By \eqref{eq:polarized-inverse-sums}, the matrices of the cotangent map in the two cases are \(16I_2\) and \(12I_2\).
Both calculations hold on the open set where the projections are unramified.
The traces are regular differentials on the compact normalizations, so the equalities extend to the complete curves.
The sum includes every component of \(D_E\).
Since a homomorphism of complex abelian varieties is determined by its tangent map, these matrices prove \eqref{eq:polarized-composition}.

The adjoint relation gives \(f^\vee\lambda_T=\lambda_C\Psi\).
Hence
\[
 \lambda_{f^*\Theta_T}
 =f^\vee\lambda_Tf=\lambda_C[m],
\]
which proves the equality of polarization classes.
Finally,
\[
 \Pi^2=\frac1{m^2}f(\Psi f)\Psi=\Pi,\qquad
 \Pi^\dagger=\frac1m f\Psi=\Pi.
\]
\end{proof}

We now describe the finite kernel of \(f\) and the complementary abelian subvariety.
We put
\[
 K=\ker f,\qquad h_f=\#K,\qquad
 U=\operatorname{im}f,\qquad V=(\ker\Psi)^0,
\]
and write \(f=if'\), where \(i:U\hookrightarrow J_T\) is the inclusion and \(f':J_C\to U\) is the induced map.
We denote the induced polarization by \(\lambda_U=i^\vee\lambda_Ti\).
We define the two addition maps by
\[
 a:U\times V\longrightarrow J_T,\quad (u,v)\longmapsto u+v,\qquad
 \widetilde a:J_C\times V\longrightarrow J_T,\quad(c,v)\longmapsto f(c)+v.
\]

Then we have the following corollary.
\begin{corollary}\label{cor:polarized-kernel-complement}
Under the assumptions of Theorem~\ref{thm:polarized-composition}, the group \(K\) is a finite isotropic subgroup of \(J_C[m]\) for the \(m\)-Weil pairing, and \(h_f\mid m^2\).
Moreover,
\begin{equation}\label{eq:polarized-complement}
 \operatorname{im}(m\operatorname{Id}_{J_T}-f\Psi)=V,\qquad
 \pi_0(\ker\Psi)\simeq\ker((f')^\vee),\qquad
 \#\pi_0(\ker\Psi)=h_f.
\end{equation}
We have
\begin{equation}\label{eq:polarized-induced-degree}
 U\cap V=\ker\lambda_U,\qquad
 \deg\lambda_U=\frac{m^4}{h_f^2}.
\end{equation}
The maps \(a,\widetilde a\) are isogenies, with
\begin{equation}\label{eq:polarized-addition-degrees}
\begin{aligned}
 \ker a&=\{(u,-u):u\in U\cap V\},&
 \deg a&=\frac{m^4}{h_f^2},\\
 \ker\widetilde a
 &=\{(c,-f(c)):c\in J_C[m],\ f(c)\in V\},&
 \deg\widetilde a&=\frac{m^4}{h_f}.
\end{aligned}
\end{equation}
The dimension of \(V\) is \(5\) in the quintic case and \(2\) in the sextic case.
\end{corollary}
\begin{proof}
The identity \(\Psi f=[m]\) makes \(df\) injective and gives \(K\subset J_C[m]\).
We write \(J_C=W_C/\Lambda_C,\ J_T=W_T/\Lambda_T\), and denote by \(\widetilde f\) the linear map from \(W_C\) to \(W_T\) that induces \(f\).
We denote the Riemann forms of \(\lambda_C,\lambda_T\) by \(\mathcal E_C,\mathcal E_T\), respectively.
The equality \(f^*[\Theta_T]=m[\Theta_C]\) gives
\[
 \mathcal E_T(\widetilde f u,\widetilde f v)
 =m\mathcal E_C(u,v).
\]
If \(u,v\) represent points of \(K\), then \(\widetilde fu\) and \(\widetilde fv\) lie in \(\Lambda_T\).
Thus \(m\mathcal E_C(u,v)\) is an integer, and the \(m\)-Weil pairing \(e_m\) satisfies
\[
 e_m(u\bmod\Lambda_C,v\bmod\Lambda_C)
 =\exp(2\pi\sqrt{-1}\,m\mathcal E_C(u,v))=1.
\]
The pairing on \(J_C[m]\) is perfect.
Its restriction to each primary component shows that an isotropic subgroup has order dividing \(m^2\), since \(\dim J_C=2\).

The image of \(m\operatorname{Id}_{J_T}-f\Psi\) lies in \(V\).
On \(V\), this homomorphism equals \([m]_V\), so its image is all of \(V\).
We put \(j=i^\vee\lambda_T:J_T\to U^\vee\).
The dual of the inclusion \(i\) has connected kernel \((J_T/U)^\vee\).
Hence \(\ker j\) is connected.
Since
\[
 (f')^\vee j=f^\vee\lambda_T=\lambda_C\Psi,
\]
we have \(\ker j=V\) and
\[
 \ker\Psi/V\simeq\ker((f')^\vee).
\]
The isogenies \(f'\) and \((f')^\vee\) have degree \(h_f\).
This proves \eqref{eq:polarized-complement}.
The restriction of \(j\) to \(U\) is \(\lambda_U\), so \(U\cap V=\ker\lambda_U\).
Also,
\[
 (f')^\vee\lambda_Uf'=\lambda_C[m].
\]
Taking degrees gives \(h_f^2\deg\lambda_U=m^4\).

The tangent spaces of \(U\) and \(V\) form a direct sum, since \(\Psi f=[m]\).
Thus \(a\) is an isogeny.
Its kernel and degree follow from \(U\cap V=\ker\lambda_U\).
The factorization
\[
 \widetilde a=a\circ(f'\times\operatorname{Id}_V)
\]
gives the degree of \(\widetilde a\).
The kernel of \(\widetilde a\) has the form in \eqref{eq:polarized-addition-degrees}, since \(f(c)\in V\) implies \([m]c=\Psi f(c)=0\).
\end{proof}

\subsection{Division of the homomorphism by two}
\label{subsec:integral-normalization}
We compute the action of \(f=\Psi^\dagger\) on \(J_C[2]\) and divide \(f\) by two in \(\operatorname{Hom}(J_C,J_T)\).
We retain the correspondences and notation of Theorems~\ref{thm:period-correspondence} and \ref{thm:polarized-composition}.
We denote the ramification divisor of the hyperelliptic projection \(T_E\to\Ps^1\) by \(\mathcal R_T\).
This divisor is the sum of \(16\) finite points in the quintic case and \(10\) finite points in the sextic case.

Then we have the following proposition.
\begin{proposition}\label{prop:integral-normalization}
Suppose that \(\sigma\geq1\), and that \(Q_E,S_E\) are squarefree.
For each finite Weierstrass point \(W\) of \(C_E\), we have the equality of effective divisors
\begin{equation}\label{eq:weierstrass-image-divisor}
 q_*p^*W=\mathcal R_T.
\end{equation}
Moreover, \(J_C[2]\subset\ker f\), and there is a unique homomorphism \(f_0:J_C\to J_T\) such that
\begin{equation}\label{eq:integral-normalized-map}
\begin{gathered}
 f=2f_0,\qquad
 \Psi=2\Psi_0,\qquad \Psi_0=f_0^\dagger,\\
 \Psi_0f_0=[n],\qquad
 n=\begin{cases}4&\text{for the quintic pencil},\\
                 3&\text{for the sextic pencil}.
   \end{cases}
\end{gathered}
\end{equation}
The homomorphism \(f_0\) satisfies
\begin{equation}\label{eq:integral-normalized-polarization}
 f_0^*[\Theta_T]=n[\Theta_C],\qquad
 \Pi=\frac1n f_0\Psi_0.
\end{equation}
\end{proposition}
\begin{proof}
First, we consider the quintic pencil.
We write \(W_i=(v_i,0)\) for the five finite Weierstrass points, and \(B_k=(r_k,0)\) for the sixteen ramification points of \(T_E\).
All \(v_i,r_k\) are nonzero, since \(Q_E(0)=S_E(0)=1\).
At \(B_k\), we have \(\mu(r_k)=E\) and
\[
 P_{r_k}(z)P_{r_k}(-z)=Q_E(-z^2).
\]
The polynomial on the right has ten distinct nonzero roots.
Exactly one of \(\sqrt{-v_i},-\sqrt{-v_i}\) is a root of \(P_{r_k}\), and this root is simple.
Thus there is exactly one point of the correspondence above \(B_k\) that maps to \(W_i\).
The coordinate \(\xi\) is a local parameter on \(T_E\) at \(B_k\), since \(S_E'(r_k)\ne0\).
The simple root of \(P_{r_k}\) gives one local graph \(z=z(\xi)\) on the normalization.
On this graph,
\[
 y=\frac{\alpha z(\xi)}{r(\xi)^4}\xi
\]
has a nonzero linear coefficient.
Since \(Q_E'(v_i)\ne0\), the coordinate \(y\) is a local parameter on \(C_E\) at \(W_i\).
Hence the ramification index of \(p\) is one at each of these sixteen points.
The degree of \(p\), including all components, is sixteen, so these points exhaust \(p^{-1}(W_i)\).
There are no additional contributions at \(r=0\) or \(r=\infty\).
This proves \eqref{eq:weierstrass-image-divisor} in the quintic case.

Next, we consider the sextic pencil in the quotient coordinates \(x=r^2,\ h=z/r\).
At a ramification point \(B_k=(x_k,0)\), the norm identity gives
\[
 \Pi_{x_k}(h)\Pi_{x_k}(-h)=Q_E(-x_kh^2).
\]
For each of the six finite Weierstrass points \(W_i\), exactly one of \(h=\sqrt{-v_i/x_k}\) and \(h=-\sqrt{-v_i/x_k}\) is a root of \(\Pi_{x_k}\).
The root is simple, and
\[
 y=\frac{\alpha h}{x^2}\xi
\]
again has a nonzero linear coefficient.
Each of the ten points above \(W_i\) has multiplicity one, and these points exhaust the fiber of \(p\) over \(W_i\), since \(p\) has degree ten.
The quotient coordinates already identify the points exchanged by the simultaneous sign change, so we count ten points.
This proves \eqref{eq:weierstrass-image-divisor} in the sextic case.
Both arguments apply to every smooth fiber and account for every component of \(D_E\).
In particular, \(f([W_i-W_j])=0\) for all finite Weierstrass points \(W_i,W_j\).

For the quintic pencil, we denote the point at infinity by \(W_\infty\), and put \(a_i=[W_i-W_\infty]\).
The principal divisors
\[
 \operatorname{div}(v-v_i)=2W_i-2W_\infty,\qquad
 \operatorname{div}(y)=\sum_{i=1}^5W_i-5W_\infty
\]
give \(2a_i=0\) and \(\sum_i a_i=0\).
The images \(f(a_i)\) are all equal.
Thus \(2f(a_1)=5f(a_1)=0\), and \(f(a_1)=0\).
The classes \(a_i\) generate \(J_C[2]\).
To verify this, we consider a function with its only pole at \(W_\infty\), of order at most two.
Such a function is a linear combination of \(1,v\).
Such a function cannot have a simple zero at one Weierstrass point or simple zeros at two distinct Weierstrass points.
Using \(\sum_i a_i=0\), we reduce every other possible relation to a relation among one or two of the classes \(a_i\).
Hence the only relation among the five classes \(a_i\) is \(\sum_ia_i=0\), and they generate sixteen distinct classes.
Since \(\#J_C[2]=16\), these classes give all of \(J_C[2]\).
For the sextic pencil, sending one of the six finite Weierstrass points to infinity gives a quintic model.
The same argument shows that differences of the six finite points generate \(J_C[2]\).
Therefore \(J_C[2]\subset\ker f\) in both cases.

Finally, we descend \(f\) through the quotient \([2]:J_C\to J_C/J_C[2]\simeq J_C\).
The quotient gives a unique algebraic homomorphism \(f_0\) with \(f=f_0\circ[2]=2f_0\).
Taking adjoints gives \(\Psi=2f_0^\dagger\).
The identity \(\Psi f=[m]\) gives \(4f_0^\dagger f_0=[m]\), where \(m=16,12\).
A homomorphism from a connected abelian variety to its finite \(4\)-torsion subgroup is zero.
We therefore cancel four in the endomorphism ring of \(J_C\) and obtain \(f_0^\dagger f_0=[n]\), where \(n=m/4\).
The adjoint relation gives \(f_0^\vee\lambda_Tf_0=\lambda_C[n]\), which proves the first equality in \eqref{eq:integral-normalized-polarization}.
Substituting \(f=2f_0\) and \(\Psi=2\Psi_0\) into \(\Pi=f\Psi/m\) gives the second equality in \eqref{eq:integral-normalized-polarization}.
\end{proof}

We put \(K_0=\ker f_0\), \(\kappa=\#K_0\), and define
\[
 \widetilde a_0:J_C\times V\longrightarrow J_T,\qquad
 (c,v)\longmapsto f_0(c)+v,
\]
where \(U=\operatorname{im}f_0=\operatorname{im}f\) and \(V=(\ker\Psi)^0\).
We retain the addition map \(a:U\times V\to J_T\) and the induced polarization \(\lambda_U\).
Then we have the following lemma.
\begin{lemma}\label{lem:normalized-kernel-bound}
Under the assumptions of Proposition~\ref{prop:integral-normalization}, the group \(K_0\) is isotropic in \(J_C[n]\), and
\[
 \kappa\mid n^2,\qquad \kappa<n^2.
\]
In particular, \(\kappa\leq8\) for the quintic pencil, and \(\kappa\in\{1,3\}\) for the sextic pencil.
\end{lemma}
\begin{proof}
We apply the argument using Riemann forms in the proof of Corollary~\ref{cor:polarized-kernel-complement} to \(f_0^*[\Theta_T]=n[\Theta_C]\), and obtain \(K_0\subset J_C[n]\), the isotropy of \(K_0\), and \(\kappa\mid n^2\).
The same argument also gives \(\deg\lambda_U=\deg a=n^4/\kappa^2\).
If \(\kappa=n^2\), the addition map \(a\) for the complementary abelian subvarieties would identify the principally polarized Jacobian \(J_T\) with a product of two positive-dimensional principally polarized abelian varieties.
For a smooth connected curve of genus \(g\), the canonical theta divisor is the image of the \((g-1)\)-st symmetric power of the curve and is irreducible; see \cite[Theorems~5.1(a) and~6.6]{Milne1986Jacobian}.
Every effective representative of the principal polarization of the Jacobian of the curve is a translate of this divisor.
The theta divisor of a product of two positive-dimensional principally polarized abelian varieties is reducible, which is a contradiction.
Thus \(\kappa<n^2\).
\end{proof}

\subsection{Determination of the kernel by monodromy}
\label{subsec:kernel-monodromy}
We determine the kernel \(\ker f_0\) by the monodromy of the family of source curves.
We fix \(\sigma\geq1\) and write \(B_\sigma\) for the set of \(E\in\C\) for which \(Q_E,S_E\) are squarefree.
This set is the complement of finitely many points.
We retain \(K_0=\ker f_0\), \(n=4,3\), and the notation of Proposition~\ref{prop:integral-normalization}.

Then we have the following lemma.
\begin{lemma}\label{lem:kernel-local-system}
Over \(B_\sigma\), the homomorphisms \(f_0\) define a morphism between the local systems of integral homology.
The groups \(K_0\subset J_C[n]\) form a finite local subsystem that is invariant under monodromy.
Over \(B_\sigma\) and over the set of \(E\in\C\) for which \(C_E\) is smooth, the monodromy representations of the source family have the same image.
\end{lemma}
\begin{proof}
On a simply connected open subset of \(B_\sigma\), we choose flat bases of integral homology for the two smooth projective families.
We use the basis \(dv/y,v dv/y\) of relative holomorphic differentials on \(C_E\).
The trace formulas of Theorem~\ref{thm:period-correspondence} have coefficients independent of \(E\), and the periods of the two traces over flat cycles vary continuously.
We write \(P_C(E)\) for the \(2\times4\) period matrix of the source curve and \(L(E)\) for the \(2\times2g(T_E)\) matrix of periods of the two traces on the target curve.
The real matrix
\[
 R_C(E)=\begin{pmatrix}\Re P_C(E)\\\Im P_C(E)\end{pmatrix}
\]
is invertible.
In fact, a real homology class whose holomorphic periods vanish also has vanishing antiholomorphic periods, so it is zero by the Hodge decomposition and the nondegenerate period pairing.
We therefore obtain the following matrix for the action of the already defined homomorphism \(\Psi\) on the homology of the fiber at \(E\):
\[
 M_\Psi(E)=R_C(E)^{-1}
 \begin{pmatrix}\Re L(E)\\\Im L(E)\end{pmatrix}.
\]
This matrix is continuous and integral, hence locally constant.
The intersection forms of the canonical polarizations are constant in flat bases, so the matrix \(M_f\) representing the adjoint homomorphism is also locally constant.
Proposition~\ref{prop:integral-normalization} gives a unique integral matrix \(M_{f_0}=M_f/2\) in every fiber.
These matrices agree on overlaps and define the asserted morphism of local systems.
On \(n\)-torsion, \(K_0\) is the kernel of \(M_{f_0}\) modulo \(n\), so it is monodromy invariant.
This argument uses the explicit traces and does not require simultaneous normalization of the components of the correspondence.

The locus where the source curves are smooth contains \(B_\sigma\), with only finitely many additional points.
Loops generating the fundamental group of this locus can be chosen to avoid these points.
Thus the inclusion induces a surjection on fundamental groups, and the image of the monodromy representation for the source family is unchanged.
\end{proof}

Then we have the following theorem.
\begin{theorem}\label{thm:normalized-kernel-trivial}
For either specified pencil, suppose that \(\sigma\geq1\), \(E\in\C\), and \(Q_E,S_E\) are squarefree.
Then
\begin{equation}\label{eq:normalized-kernel-exact}
 \ker f_0=\{0\}.
\end{equation}
\end{theorem}
\begin{proof}
First, we consider the quintic pencil.
Using \(B,e,\Delta\) of \eqref{eq:quintic-pencil-data}, we put
\[
 C_\sigma=\frac{4\sigma(2\sigma^2+\sigma+1)}{(\sigma+1)^3},
 \qquad A_\sigma(v)=1+Bv+ev^2,\qquad
 T_\sigma(v)=1+C_\sigma v+(e/\sigma)v^2.
\]
Coefficient comparison gives
\begin{equation}\label{eq:quintic-critical-factorization}
 vQ_0'(v)-Q_0(v)=A_\sigma(v)T_\sigma(v)(4\sigma v-1).
\end{equation}
For the map \(\varphi_\sigma(v)=-Q_0(v)/v\) of degree five, the roots of \(A_\sigma,T_\sigma\) have critical values \(0,\Delta\), respectively.
The assertion for \(T_\sigma\) also follows from \(Q_0(v)+\Delta v=(1+\sigma^2v)T_\sigma(v)^2\).
The remaining critical point and its value are
\begin{equation}\label{eq:quintic-simple-critical-value}
 v_*=\frac1{4\sigma},\qquad
 E_*=-\frac{(4\sigma+1)(4\sigma^3+9\sigma^2+10\sigma+2)^2}
 {4(\sigma+1)^6}<0.
\end{equation}
Since \(A_\sigma(v_*),T_\sigma(v_*)>0\), the critical point \(v_*\) is simple.
Its value differs from \(0,\Delta\), which are nonnegative.
Thus the local monodromy of \(\varphi_\sigma\) around \(E_*\) is a transposition, including when \(\sigma=1\).
The covering \(\varphi_\sigma\) of degree five is connected, so its monodromy is transitive.
A transitive group of prime degree is primitive.
The conjugates of a transposition give a graph whose connected components are blocks; primitivity makes this graph connected, and its edge transpositions generate \(S_5\).
Consequently, the permutations induced by continuation of the roots of \(Q_E\) around loops form \(S_5\).
By Lemma~\ref{lem:kernel-local-system}, continuation around loops in \(B_\sigma\) induces the same permutations of the roots.

The point at infinity is a fixed Weierstrass section of the quintic family.
The usual description by differences of Weierstrass points identifies \(J_C[2]\) with the even-weight subspace of \(\mathbb F_2^5\).
A nonzero vector has weight two or four.
The orbit of a vector of weight two spans this subspace, and differences of vectors in the orbit of a vector of weight four give vectors of weight two.
Thus this \(S_5\)-module of dimension four is irreducible.
If \(K_0\neq0\), then \(K_0\subset J_C[4]\) has nonzero two-torsion.
Monodromy invariance forces \(K_0[2]=J_C[2]\), so \(\#K_0\geq16\), contrary to Lemma~\ref{lem:normalized-kernel-bound}.

We also record the discriminant obtained from \eqref{eq:quintic-critical-factorization}:
\begin{equation}\label{eq:quintic-full-discriminant}
 \operatorname{disc}_v Q_E=256e^6E^2(E-\Delta)^2(E-E_*).
\end{equation}
The resultants of \(A_\sigma,T_\sigma,4\sigma v-1\) with \(Q_E\) are \(e^4E^2\), \((e/\sigma)^4(E-\Delta)^2\), and \((4\sigma)^4(E-E_*)\).
The discriminant of \(Q_E\) is their product divided by the leading coefficient \(e^2\) of \(Q_E\).

Next, we consider the sextic pencil, with \(H(v)=1+Av+Bv^2+Fv^3\) and \(F>0\).
We make the base change and coordinate change
\[
 E=t^{-5},\qquad u=tv,\qquad w=t^3y.
\]
The equation of \(C_E\) becomes
\begin{equation}\label{eq:sextic-infinity-model}
 w^2=(Fu^3+Btu^2+At^2u+t^3)^2+u.
\end{equation}
At \(t=0\), the right-hand side of \eqref{eq:sextic-infinity-model} is \(u(F^2u^5+1)\).
Its derivative is \(1\) at zero and \(-5\) at each of its other five roots.
In the coordinates \(s=1/u,W=w/u^3\), we have
\[
 W^2=(F+Bts+At^2s^2+t^3s^3)^2+s^5.
\]
At \(s=t=0\), the two points \(W=\pm F\) are smooth.
With these two charts, the double cover of \(\Ps^1\) gives a smooth proper family of curves of genus two near \(t=0\).
We put \(\varepsilon_5=\exp(2\pi\sqrt{-1}/5)\).
The deck action is
\[
 (t,u,w)\longmapsto(\varepsilon_5t,\varepsilon_5u,\varepsilon_5^3w).
\]
On the holomorphic differentials \(du/w,u du/w\), the eigenvalues of the deck action on the fiber at \(t=0\) are \(\varepsilon_5^3,\varepsilon_5^4\).
Together with their complex conjugates, these give the characteristic polynomial on first cohomology
\begin{equation}\label{eq:sextic-infinity-monodromy}
 \Phi_5(X)=X^4+X^3+X^2+X+1.
\end{equation}
Transport in this smooth proper family identifies the monodromy of the source family at infinity with this action or its inverse, according to the orientation of the loop.
Since the multiplicative order of \(3\) modulo \(5\) is four, \(\Phi_5\) is irreducible over \(\mathbb F_3\).
The action on \(J_C[3]\), equivalently on first homology modulo three, is therefore irreducible.
Lemma~\ref{lem:normalized-kernel-bound} gives \(\#K_0=1\) or \(3\).
By Lemma~\ref{lem:kernel-local-system}, a kernel of order three would be a nonzero proper invariant subspace of \(J_C[3]\), which contradicts the irreducibility of the action on \(J_C[3]\).
Thus \(K_0=0\) in both families.
\end{proof}

We write \(\lambda_V\) for the induced polarization on \(V\).
Then we have the following corollary.
\begin{corollary}\label{cor:determined-polarization}
Under the assumptions of Theorem~\ref{thm:normalized-kernel-trivial}, the map \(f_0:J_C\to J_T\) is an embedding, and
\begin{equation}\label{eq:determined-kernel-polarizations}
\begin{gathered}
 \ker f=J_C[2],\qquad \ker\Psi_0=V,\qquad
 \#\pi_0(\ker\Psi)=16,\\
 \operatorname{type}(\lambda_U)=(n,n),\qquad
 \operatorname{type}(\lambda_V)=
 \begin{cases}(1,1,1,4,4)&\text{quintic},\\(3,3)&\text{sextic},\end{cases}\\
 U\cap V=f_0(J_C[n])\simeq(\Z/n\Z)^4.
\end{gathered}
\end{equation}
The maps \(a:U\times V\to J_T\) and \(\widetilde a_0:J_C\times V\to J_T\) have degree \(n^4\), namely \(256\) in the quintic case and \(81\) in the sextic case.
The map \(\widetilde a:J_C\times V\to J_T\), \((c,v)\mapsto f(c)+v\), has degree \(16n^4\), namely \(4096\) in the quintic case and \(1296\) in the sextic case, and
\begin{equation}\label{eq:determined-addition-kernels}
\begin{aligned}
 \ker a&=\{(f_0(c),-f_0(c)):c\in J_C[n]\},\\
 \ker\widetilde a&=\{(c,-2f_0(c)):c\in J_C[2n]\}.
\end{aligned}
\end{equation}
The homomorphism \(f_0\) is not divisible by any integer \(d\geq2\) in the group of homomorphisms, and the only positive integers dividing \(f\) in this group are \(1,2\).
\end{corollary}
\begin{proof}
An injective homomorphism of complex abelian varieties is an isomorphism onto its image.
Hence the pullback equality \(f_0^*[\Theta_T]=n[\Theta_C]\) shows that \(\lambda_U\) has type \((n,n)\).
The dual of an embedding has connected kernel, so \(\Psi_0\) is surjective and its kernel equals \(V\).
Since \(f=2f_0\), the kernel of \(f\) is \(J_C[2]\), and duality gives the stated number of connected components of \(\ker\Psi\).
For \(u=f_0(c)\), we have \(\Psi_0(u)=nc\).
Thus \(U\cap V=f_0(J_C[n])\), which gives the kernel of \(a\) and its order \(n^4\).
The map \(f_0\times\operatorname{Id}_V\) identifies \(\widetilde a_0\) with \(a\).
For the homomorphism \(f=2f_0\), we have \(\Psi_0(2f_0(c))=2nc\), which gives the kernel of \(\widetilde a\) and its order \((2n)^4\).
Since \(U\) and \(V\) are complementary with respect to the principal polarization, the kernels of \(\lambda_U\) and \(\lambda_V\) are both identified with \(U\cap V\), as in the lattice argument in the proof of Corollary~\ref{cor:polarized-kernel-complement}.
The nontrivial elementary divisors of \(\lambda_U\) and \(\lambda_V\) therefore coincide.
Filling the remaining entries with ones gives the asserted type of \(\lambda_V\).
If \(f_0\) is divisible by an integer \(d\geq2\), then \(J_C[d]\subset\ker f_0\), which is impossible.
If \(f\) is divisible by an even integer \(d\), cancellation of two gives \(d=2\).
For odd \(d>1\), B\'ezout's identity for \(2\) and \(d\) would make \(f_0\) divisible by \(d\), which is also impossible.
\end{proof}

\subsection{A double cover and a map of degree five}
\label{subsec:quintic-lifting-tower}
We identify \(T_E\) with a component of the construction of Kanev and Lange, which chooses one lift of each root of the quintic polynomial.
We use the notation \(Q_E,e,\alpha,P_r,\mu(r)\) of Theorems~\ref{thm:quintic-two-term} and \ref{thm:period-correspondence} for the quintic pencil.
Then we have the following proposition.
\begin{proposition}\label{prop:quintic-lifting-tower}
Suppose that \(\sigma\geq1\), \(E\in\C\), and \(Q_E,S_E\) are squarefree for the quintic pencil.
The smooth projective models of
\begin{equation}\label{eq:quintic-lifting-tower}
\begin{gathered}
 \widetilde C_E:\ y^2=Q_E(-z^2),\qquad
 C'_E:\ t^2=-Q_E(v)/v,\\
 \widetilde C_E\xrightarrow{\pi} C'_E\xrightarrow{g}\Ps^1_t,
 \qquad(z,y)\longmapsto(v=-z^2,t=y/z)\longmapsto t
\end{gathered}
\end{equation}
have genera four and two, and \(\deg\pi=2\), \(\deg g=5\).
Here \(t\) denotes the coordinate on \(\Ps^1_t\).
The map \(\pi\) is branched at the two points of \(C'_E\) above \(v=\infty\), both of which lie over \(t=\infty\).
Over a generic \(t\), we divide the choices of one lift \(z_j\) for each of the five points in \(g^{-1}(t)\) into two sets of sixteen, according to \(\prod_jz_j=\pm1/e\).
The normalization of the component with product \(-1/e\) is \(T_E\), with the map to \(\Ps^1_t\) given by \(t=\alpha\xi/r^4\).
\end{proposition}
\begin{proof}
Since \(Q_E(0)=1\), substituting \(-z^2\) preserves squarefreeness and gives a polynomial of degree ten.
Thus \(\widetilde C_E\) has genus four.
The quadratic extension defining \(C'_E\) is branched at the five roots of \(Q_E\) and at \(v=0\), so \(C'_E\) has genus two.
There are two points above \(v=\infty\), since the pole order of \(-Q_E(v)/v\) there is four.
The involution of \(\pi\) is \((z,y)\mapsto(-z,-y)\).
It exchanges the two points at \(z=0\).
In the chart \(h=1/z,Y=y/z^5\), it acts by \((h,Y)\mapsto(-h,Y)\), so the two points at infinity are fixed.
There are no other fixed points.
The pole divisor of \(t\) has multiplicity one at the point above \(v=0\) and multiplicity two at each point above \(v=\infty\).
Hence \(\deg g=1+2+2=5\).

For fixed \(t\), the five coordinates \(v_j\) are the roots of \(Q_{E+t^2}\).
Each has two lifts with \(z_j^2=-v_j\), giving thirty-two choices.
Since the constant and leading coefficients of \(Q_{E+t^2}\) are \(1,e^2\), we have \((\prod_jz_j)^2=1/e^2\).
The equality \(P_r(0)=1\) and the leading coefficient \(e\) of \(P_r\) give \(\prod_jz_j=-1/e\).
The expression for \(r\) in terms of the coefficients is given before Theorem~\ref{thm:polarized-composition}.
Using this expression and \(\deg\mu=16\), we realize all sixteen choices with \(\prod_jz_j=-1/e\).
The equation \(t^2=\mu(r)-E\) becomes \(t=\alpha\xi/r^4\) on \(T_E\).
Since \(S_E\) is squarefree, this curve is connected.
The expression for \(r\) identifies the function field of the selected component with that of \(T_E\), which gives the asserted normalization.
\end{proof}

\begin{remark}\label{rem:kanev-lange-scope}
The construction of Proposition~\ref{prop:quintic-lifting-tower}, which chooses one lift of each root, is given in \cite[\S\S2.13--2.14, author manuscript arXiv:0707.0364v1]{KanevLange2008Polarization}.
Remark~3.9 in that manuscript extends the constructions and correspondence identities of \(\S\S3.2\)--\(3.8\) to arbitrary \(B_\ell\)-coverings, allowing the nonsingular curves in the construction to be reducible.
For the maps in Proposition~\ref{prop:quintic-lifting-tower}, the double cover is ramified and its two branch points have the same image under \(g\).
Thus the \'etale and simple ramification assumptions of \cite[Proposition~4.6, the same author manuscript]{KanevLange2008Polarization} fail, so the conclusion of that proposition about the polarization does not apply directly.
For the two specified pencils, we give an explicit rational component of the curve defined by the norm equation and its full real path, together with the kernel and polarization calculations of Theorem~\ref{thm:normalized-kernel-trivial} and Corollary~\ref{cor:determined-polarization}.
\end{remark}

\begin{remark}
The division \(f=2f_0\) takes place in the group of homomorphisms of abelian varieties.
It does not divide the effective correspondence coefficient by coefficient.
We determine the kernel only for the specified homomorphism \(f_0\).
We do not determine which multiplication maps arise from compositions of other homomorphisms or correspondences.
\end{remark}

\begin{remark}
If the induced polarization on \(U\) has type \((d_1,d_2)\), then \(d_1d_2=m^2/h_f\).
Corollary~\ref{cor:determined-polarization} gives \(K=J_C[2]\), \(h_f=16\), and the type \((n,n)\) of the induced polarization on \(U\).
The original map \(f\) has a nontrivial kernel, but \(f_0\) is an embedding.
The integer \(m\) in \eqref{eq:polarized-composition} concerns only the specified correspondence; we do not determine which multiplication maps arise from other correspondences.
Moreover, \(U\cap\ker\Psi=f(J_C[m])\simeq J_C[m]/K\) has order \(m^4/h_f\), and can differ from \(U\cap V\).
\end{remark}

\begin{remark}
The squarefreeness assumption concerns the assertions about the curves and their Jacobians.
For example, in the sextic case with \(\sigma>1\), the curve \(C_\Delta\) is singular, even though \(Q_\Delta\) is positive on the positive real axis.
The transformations of Theorems~\ref{thm:quintic-two-term} and \ref{thm:sextic-two-term} do not require squarefree fibers.
Corollary~\ref{cor:polarized-kernel-complement} gives the isogeny obtained by adding points of the two complementary abelian subvarieties.
Corollary~\ref{cor:determined-polarization} determines the finite kernel of \(\Psi^\dagger\) and the type of the induced polarization on its image.
We do not determine which multiplication maps arise from compositions of other homomorphisms or correspondences.
\end{remark}

For the second differential \(v dv/y\), we use the derivative \(ds_3/d\mu\) computed in the following lemma.
\begin{lemma}\label{lem:third-newton-kernel}
Suppose that \(N=5\) or \(6\), \(Q_0\in\R[v]\), \(\deg Q_0=N\), \(Q_0(v)>0\) for \(v\geq0\), \(Q_0(0)=1\), and \(Q_\mu(v)=Q_0(v)+\mu v\), where \(\mu\geq0\).
We denote the roots of \(Q_\mu\) by \(\rho_j\) and choose each square root \(\sqrt{-\rho_j}\) with positive real part.
We put \(z_j=-\sqrt{-\rho_j}\) and \(s_3(\mu)=\sum_jz_j^3\).
Then
\[
 \frac{ds_3}{d\mu}=\frac3{2\pi}
 \int_0^\infty\frac{v^{3/2}}{Q_\mu(v)} dv>0.
\]
\end{lemma}
\begin{proof}
We first assume that the roots are simple.
Differentiating \(Q_\mu(\rho_j)=0\) gives
\[
 \frac{ds_3}{d\mu}=-\frac32\sum_j
       \frac{\rho_j\sqrt{-\rho_j}}{Q_\mu'(\rho_j)}.
\]
Since \(N\geq3\), the partial fraction expansion of \(v/Q_\mu(v)\) has residues whose sum is zero.
Multiplying this expansion by \(v\), we obtain
\[
 \frac{v^2}{Q_\mu(v)}
 =\sum_j\frac{\rho_j^2}{Q_\mu'(\rho_j)}\frac1{v-\rho_j}.
\]
Apply the convergent beta integral \cite[(5.12.3)]{DLMF} with the factor \(v^{-1/2}\).
Since \(\rho_j^2(-\rho_j)^{-1/2}=-\rho_j\sqrt{-\rho_j}\), we obtain the formula.
For multiple roots, the contour integral defining \(s_3(\mu)\) gives convergence of \(ds_3/d\mu\) under the perturbation \(Q_0(v)+\varepsilon v\).
The perturbed integrands are dominated by the unperturbed integrand, which has orders \(v^{3/2}\) at zero and \(v^{3/2-N}\) at infinity.
Thus the formula extends to multiple roots by the argument of Lemma~\ref{lem:root-kernel}.
\end{proof}

By this lemma, we obtain the following corollary.
\begin{corollary}\label{cor:two-real-abelian-integrals}
Under the assumptions on the real paths in Theorems~\ref{thm:quintic-two-term} and \ref{thm:sextic-two-term}, we choose \(y=\sqrt{Q_E(v)}>0\) on \(v\geq0\).
In the quintic case, we choose \(\xi=\sqrt{S_E(r)}>0\) for \(0<r<L\) and integrate from \(L\) to \(0\).
In the sextic case, we choose \(\xi=\sqrt{S_E(x)}>0\) for \(0<x<L^2\) and integrate from \(L^2\) to \(0\).
For \(k=0,1\), we have
\[
 \int_0^\infty\frac{v^k dv}{\sqrt{Q_E(v)}}
 =\begin{cases}
 \displaystyle\int_L^0 q_*p^*\left(\frac{v^k dv}{y}\right),
     &\text{quintic case},\\[6pt]
 \displaystyle\int_{L^2}^0 q_*p^*\left(\frac{v^k dv}{y}\right),
     &\text{sextic case}.
 \end{cases}
\]
The traces on the right-hand side are the explicit differentials in Theorem~\ref{thm:period-correspondence}.
The integral identity also holds at nonsquarefree fibers in the real parameter ranges stated in the two theorems.
At such fibers, the integrands on the right-hand side are the explicit differential formulas, not traces under a correspondence between smooth curves.
\end{corollary}
\begin{proof}
We obtain the case \(k=0\) from Proposition~\ref{thm:mellin} at \(\beta=1/2\).
For \(k=1\), Lemma~\ref{lem:third-newton-kernel} and the beta integral give
\[
 \begin{aligned}
 \frac23\int_0^\infty\lambda^{-1/2}
       \left.\frac{ds_3}{d\mu}\right|_{\mu=E+\lambda} d\lambda
 &=\frac1\pi\int_0^\infty v^{3/2}
       \int_0^\infty\frac{\lambda^{-1/2}}{Q_E(v)+\lambda v}
       d\lambda dv\\
 &=\int_0^\infty\frac{v dv}{\sqrt{Q_E(v)}}.
 \end{aligned}
\]
The positive integrands justify the interchange of integrals.
Substitute \(\lambda=\mu(r)-E\) and use the trace of \(v dv/y\).
For the sextic pencil, substitute \(x=r^2\).
The square root chosen for the integrals on the right is positive on the open interval, and \(\mu'(L)\ne0\) gives an integrable square-root singularity at the finite endpoint.
\end{proof}

\begin{remark}
The real integrals in the corollary are taken along paths with endpoints, and the endpoint \(v=0\) is not a branch point of \(C_E\).
The corollary identifies real Abelian integrals rather than closed cycles.
By the norm identity and the two independent traces, we obtain the correspondence and the surjective homomorphism \(\Psi\).
\end{remark}

\section*{Acknowledgements}
The author used OpenAI Codex for computational exploration and assistance with drafting and revision.

\printbibliography
\end{document}